\documentclass[10pt,a4paper,leqno]{amsart}
\usepackage{amssymb}
\usepackage{graphicx}
\usepackage{pdfsync}
\usepackage{xspace}
\usepackage{fancyhdr}
\usepackage[english]{babel}
\usepackage{amsfonts}
\usepackage{latexsym}
\usepackage{graphics}
\usepackage{hyperref}
\usepackage{pifont,bbding}
\usepackage{color}
\usepackage{bm}
\usepackage{enumerate,amsthm,amsmath,comment,psfrag}
 \usepackage{mathrsfs} 
 \usepackage{nicefrac}
 \usepackage[makeroom]{cancel}

\theoremstyle{plain}%
\newtheorem{remark}{Remark}[section]
\theoremstyle{plain}
\newtheorem{lemma}{Lemma}[section]
\newtheorem{proposition}{Proposition}[section]
\newtheorem{theorem}{Theorem}[section]

\numberwithin{equation}{section}
\newcommand{\ep}{\hbar}%

\newcommand{\Om}{\varOmega}
\newcommand{\D}{\varDelta}
\newcommand{\ii}{\mathrm{i}}

\newcommand{\pa}{\bar{\partial}}

\newcommand{\p}{\partial}
\newcommand{\ddt}{\frac{d}{dt}}

\newcommand{\nph}{{n+\frac12}}
\newcommand{\nmh}{{n-\frac12}}

\newcommand{\xv}{\mathbf{x}}
\newcommand{\V}{\mathsf{v}}

\newcommand{\Dh}{\varDelta_h}
\newcommand{\E}{\mathcal{E}}
\newcommand{\Hf}{\mathcal{H}}
\newcommand{\Kc}{\mathcal{K}}

\newcommand{\Pc}{\mathcal{P}}
\newcommand{\R}{\mathcal{R}}
\newcommand{\M}{\mathcal{M}}
\newcommand{\Chi}{\mathcal{X}}
\newcommand{\Rc}{\mathcal{R}e}

\newcommand{\Pb}{\mathbb{P}}
\newcommand{\Rb}{\mathbb{R}}
\newcommand{\Rs}{\mathscr{R}}

\newcommand{\Cb}{\mathbb{C}}
\newcommand{\Xb}{\mathbb{X}}

\newcommand{\I}{\mathcal{I}}

\newcommand{\T}{\mathcal{T}}

\newcommand{\Vsc}{\mathcal{V}}

\newcommand{\Th}{\mathcal{T}_h}
\newcommand{\Vh}{\Xb}
\newcommand{\Pro}{\mathcal{P}}

\newcommand{\Les}{ \mathscr{L}}
\newcommand{\Eloc}{\varepsilon}%

\newcommand{\hU}{ \hat{U}}

\definecolor{fdgreen}{rgb}{0,0.5,0}%

\definecolor{fdcorr}{rgb}{0.6,0,0.7}%

\makeatletter
\newcommand*\bigcdot{\mathpalette\bigcdot@{.5}}
\newcommand*\bigcdot@[2]{\mathbin{\vcenter{\hbox{\scalebox{#2}{$\m@th#1\bullet$}}}}}
\makeatother
\definecolor{fdnew}{rgb}{0.80,0.33,0}%

\definecolor{fdrev}{rgb}{0,0.5,0.55}%

\begin{document}
\title[A posteriori estimates for Schr\"odinger--Poisson]
{
A posteriori error analysis\\ for the  Schr\"odinger--Poisson system}
\date{\today}
\author{Agissilaos  Athanassoulis}
\address[Agissilaos  Athanassoulis]{Department of Mathematics, University of Dundee, Dundee DD1 4HN, Scotland, UK} \email{a.athanassoulis@dundee.ac.uk}

\author{Theodoros Katsaounis}
\address[Theodoros Katsaounis]{Department of Mathematics and  Applied Mathematics, University of Crete, GREECE \& IACM--FORTH, Heraklion, GREECE
}\email{thodoros.katsaounis@uoc.gr}
\author{Irene Kyza}
\address[Irene Kyza]{School of Mathematics \& Statistics, University of St. Andrews, St. Andrews,  United Kingdom}
\email{ika1@st-andrews.ac.uk}


\begin{abstract}
We study the numerical solution of the Schr\"odinger--Poisson system for $d\in\{1,2,3\},$ using a relaxation Crank--Nicolson discretization in time. For the spatial discretization we use conforming finite elements, and we allow the finite element space to change between time steps. 
We derive unconditional a posteriori error estimates of optimal order for both the wavefunction and the potential. This is achieved via the reconstruction technique, which recasts the discrete problem as a perturbation of the continuous Schr\"odinger--Poisson system; this requires a time-space reconstruction tailored to the relaxation scheme. The analysis is completed by nonlinear stability arguments that fully exploit the structure of the continuous problem. Finally, a bootstrap argument significantly improves the exponential term. To the best of our knowledge, these are the first rigorous a posteriori error estimates for the Schr\"odinger--Poisson system, and the first rigorous a posteriori error estimates for nonlinear dispersive equations in three spatial dimensions. Numerical results demonstrate the optimal order of the estimators.

\end{abstract}

\maketitle

\section{Introduction}\label{SecIntro}
We study the numerical solution of the Schr\"odinger--Poisson system (SPS); more specifically, we study the initial-boundary value problem with homogeneous Dirichlet boundary conditions for a wavefunction $u : \varOmega \!\times \!(0,T) \to \Cb$ and the associated potential $\V : \varOmega \!\times \!(0,T) \to \Rb$ such that $(u,\V)$ is the solution of
\begin{equation}
\label{SP} \left \{
\begin{aligned}
&u_t-\frac{\ii\ep}{2\alpha^2}\D u +\frac{\ii\beta}{\ep\alpha} \V u=0,    &&\quad\mbox{in ${\varOmega}\!\times\! (0,T)$,}& \\
&\D\V =  |u|^2,   &&\quad\mbox{in ${\varOmega}\!\times\! (0,T)$,}&\\
&u=0,\ \V=0,  &&\quad\mbox{on $\partial \varOmega\!\times\! (0,T)$,}&  \\
&u(\xv, 0)=u_0(\xv), &&\quad\mbox{in ${\varOmega}$}.& \\
\end{aligned}
\right.
\end{equation}%
The domain  $\varOmega \subset \Rb^d$, $1\le d\le 3$, is a bounded convex polyhedral domain, $T<\infty$ is a given final time, $\ep$ is the semiclassical parameter,  while $\alpha>0$ and $\beta\in\Rb$ are given constants. For $\beta>0$ system \eqref{SP} is focusing, while for $\beta < 0 $ it is defocusing.

The regularity of the continuous problem is well understood: if $u_0\in H_0^1(\varOmega)$, then the solution $(u,\V)$ of \eqref{SP} satisfies $u\in C\left([0,T];H_0^1(\varOmega)\right)$ and $\V\in C\left([0,T]; H^2(\varOmega)\cap H_0^1(\varOmega)\right)$, and it conserves the mass and the energy
\begin{align}
\mathfrak{M}(t) & := \|u(t)\|^2 = \mathfrak{M}(0), \label{MC} \\
\mathfrak{E}(t) & := \|\nabla u(t)\|^2 - \frac{\beta\alpha}{\ep^2}\|\nabla \V(t)\|^2 = \mathfrak{E}(0), \label{EC}
\end{align}
cf., e.g., \cite{BM,IZL,Cazenave}. The regularity assumption $u_0\in H_0^1(\varOmega)$ is all we need for the  final a posteriori  error estimates.

The SPS appears in many applications,  including  semiconductors \cite{RS,Karner,MRS}, plasma physics \cite{BTGIFG,Shukla}, optics \cite{Paredes} and cosmology \cite{UKH,KVS,WK,DW,Schive}. The main challenges are due to the nonlinear character of the problem and to the nonlocal character that the elliptic problem for the potential introduces. Moreover, in the focusing case, the solution may develop sharply localized structures, cf., e.g., \cite{Schive}, and therefore uniform meshes can be prohibitively costly, in particular for two and three spatial dimensions.

Several numerical methods for the SPS exist in the literature. Popular methods for the time discretization include Crank--Nicolson or Runge--Kutta-type methods, see, e.g., \cite{RS,EZ,ZC,WKWC,Zhang,RK}, time-splitting methods, see, e.g., \cite{Lubich,AKKT,ZD}, exponential-type integrators \cite{FLY} and the Gaussian beam method \cite{JWY}. For the spatial discretization, popular methods are finite differences and finite elements, see, e.g., \cite{WKWC,AKKT,ZC,YL,Zhang,BILZ}, and spectral methods, see, e.g., \cite{ZD,GSYZ,FLY}. Some of the above-mentioned papers also discuss a priori error analysis, see, e.g., \cite{Lubich,YL,AKKT,GSYZ,ZC,WKWC,FLY,Zhang,BILZ}, while some pay special attention to structure-preserving schemes (e.g., conserving a discrete energy) \cite{RS,EZ,YL,ZC,WKWC,GSYZ}. Most of the aforementioned methods use uniform time steps and meshes, and many treat the nonlinear term implicitly. This usually leads to practical difficulties, for example in the three-dimensional case, where resolving the fine-scale structures and oscillations of the solution with uniform meshes becomes prohibitively expensive; cf., e.g., \cite{Schive}. Moreover, an implicit treatment of the nonlinearity makes the a posteriori error control very difficult, as the nonlinear iterations cannot usually be solved exactly or with practical computable error bounds.

There is some work with variable time and mesh sizes \cite{AKKM,AR}, and some work with (heuristic) adaptive algorithms, cf., e.g., \cite{AR,Schive}. The a posteriori error bounds we develop here for variable meshes can be used to drive adaptive algorithms more systematically.

The literature on rigorous a posteriori error bounds for nonlinear Schr\"odinger (NLS) equations is very limited: to the best of our knowledge, there is only one paper, \cite{KK}, that deals with a posteriori error control for the NLS equation. In particular, no a posteriori error estimates exist for the SPS \eqref{SP}.

For the discretization of \eqref{SP} we use the structure-preserving relaxation Crank--Nicolson finite element (CNFE) scheme of \cite{AKKM}. That scheme was inspired by the relaxation Crank--Nicolson scheme of \cite{Besse2}. In \cite{AKKM} we generalized it to the SPS with time-dependent coefficients, included finite elements for the spatial discretization and variable time and spatial mesh sizes. We choose this scheme because it has significant advantages with regard to the a posteriori error analysis: it is explicit with respect to the nonlinearity, hence there is no need to solve a nonlinear equation in every time step, which would result in additional terms that are difficult to handle in the a posteriori error analysis. It is, however, still implicit with respect to the Laplacian, and hence it inherits strong stability properties. In addition, it satisfies discrete versions of the mass and energy conservation laws \eqref{MC}, \eqref{EC}, respecting important physical properties of the continuous problem. Recent works \cite{LYY,ZWZ,RK} also discuss relaxation-type schemes for Schr\"odinger--Poisson-type equations; in \cite{LYY,ZWZ} the a priori error analysis of the schemes is also discussed. Relaxation-type schemes were also used for the NLS equation, cf., e.g., \cite{Besse,Zouraris2,KK}.

In order to prove rigorous a posteriori error bounds for \eqref{SP} discretized by the relaxation CNFE scheme, we use the reconstruction technique \cite{MN,AMN,LM,BKM1} and introduce {\bf novel time-space reconstructions} for \eqref{SP}, which take into account that the potential is approximated only at the midpoints of the time intervals. Through the reconstructions we obtain an error equation of a form similar to a perturbed continuous SPS \eqref{SP}. The final estimates are then obtained through nonlinear PDE analysis and stability techniques similar to those used for the well-posedness of the continuous problem. This involves some highly technical steps and terms that are not usual in the study of the continuous problem. A careful use of the energy conservation \eqref{EC} of the continuous problem and appropriate Sobolev embedding inequalities are vital. The regularizing effect of the Poisson equation in \eqref{SP} is crucial for the three-dimensional case in particular.

The main contributions of this paper are the following:
\begin{itemize}
\item In Theorem \ref{thrm:main} we report  {\bf optimal order a posteriori error estimates} for both the wavefunction and the potential of the SPS \eqref{SP} in the $L^\infty\left([0,T];L^2(\varOmega)\right)$- and $L^\infty\left([0,T];H^1(\varOmega)\right)$-norms, respectively, for the relaxation CNFE scheme of \cite{AKKM}. In particular, the gradient of the potential is controlled as well. These are the first  a posteriori error estimates for Schr\"odinger--Poisson-type equations.
\item To the best of our knowledge, these are {\bf the first rigorous a posteriori error estimates for any nonlinear dispersive equation in three spatial dimensions}. For nonlinear dispersive equations, there exist a posteriori error estimates for the one-dimensional KdV equation \cite{KarMak,KX,JP,KW} and for the one- and the two-dimensional NLS equations \cite{KK}. 

Key ingredients that allow us to reach the three-dimensional case for this problem are the Sobolev embedding inequalities \eqref{SI}--\eqref{GN}, which allow us to take advantage of the $H^{-1}$-norm we obtain for $|u|^2$ from the Poisson equation of \eqref{SP}. This leads to the instrumental Lemmata~\ref{aprioriLem} and~\ref{densLem}, where the conservation laws of the continuous problem are also used. This is an important advance compared to \cite{KK}; moreover, no bound for the gradient of the reconstruction is needed here.
\item In Theorem \ref{fdFinalImpr}, we derive 
{\bf improved a posteriori error estimates for $\bm{d\in\{1,2,3\}}$ through a bootstrap argument}. 
In the initial estimates, the error itself appears in the exponent, where it is bounded through the triangle inequality by quantities of order one. With the bootstrap argument we bound it there by the a posteriori estimator already obtained, which is smaller; hence the exponent (a leading contributor to the error estimate) is significantly improved. This idea of improved estimates also appeared in \cite{KK}, but there it was carried out only for the one-dimensional case.
\item Finally, it must be stressed that {\bf these estimates apply to variable time and space meshes and are unconditional (they do not require the error to be small)}.  This makes them appropriate for the design of adaptive algorithms. Adaptivity for the SPS through rigorous a posteriori error control is an important next step.
\end{itemize}

The paper is organized as follows. In Section~\ref{SecPrelim} we set some notation and present analytical tools and results that will be used in the subsequent sections. In Section~\ref{SecTD} we discuss the a posteriori error analysis for the time-discrete scheme. While not strictly  necessary for the proof of the main results, the time-discrete analysis helps explain the fundamental difficulties and many of the key ideas in a simpler setting. This prepares the reader for the more technical analysis of the fully discrete scheme. In Section~\ref{SecFD} we start discussing the fully discrete scheme; we recall the numerical method, introduce the time-space reconstructions and discuss their properties. Section~\ref{SecFDApost} is devoted to the proofs of the a posteriori error estimates. The optimal order of the a posteriori error estimates is verified numerically in Section~\ref{SecNumerics} with a one-dimensional numerical experiment. Further numerical investigation that will include experiments in two and three spatial dimensions will be the subject of a forthcoming paper.

\section{Preliminary Results \& Tools}\label{SecPrelim} 
In this section we discuss the main tools from PDEs and functional analysis that we use in the subsequent analysis. To this end, we first introduce some notation. We denote by $\|\cdot\|$ the $L^2$-norm in $\varOmega$, while for $1\le q\le\infty$,  we include the subscript $\|\cdot\|_{L^q}$. We equip $H^1_0(\varOmega)$ with the norm $\|\nabla\cdot\|$ and we denote by $H^{-1}(\varOmega)$ the dual of $H^1_0(\varOmega)$ under that norm; we denote by $\|\cdot\|_{H^{-1}}$ the norm in $H^{-1}(\varOmega)$. By $\langle\cdot,\cdot\rangle$ we indicate either the $L^2$-inner product or the $H^{-1}$--$H^1_0$ duality pairing in $\varOmega$, depending on the context. In what follows, $C$ denotes a generic constant, not necessarily the same at each occurrence, which depends only on $d$ and $\varOmega$.

In the analysis we shall use the Poincar\'e inequality
\begin{equation}
\label{PI}
\|v\| \le C_{\mathrm{P}} \|\nabla v\|, \quad \forall v\in H^1_0(\varOmega),
\end{equation}
and the Sobolev embedding $H^1_0(\varOmega)\hookrightarrow L^6(\varOmega)$, see, e.g., \cite{AdamsFournier},
\begin{equation}
\label{SI}
\|v\|_{L^6} \le C_{\mathrm{S}} \|\nabla v\|, \quad \forall v\in H^1_0(\varOmega).
\end{equation}
We shall also use the Gagliardo--Nirenberg inequality, \cite{Brezis},
\begin{equation}
\label{GN}
\|v\|_{L^6} \le C_{\mathrm{GN}} \|\nabla v\|^{\frac{d}{3}} \|v\|^{1-\frac{d}{3}}, \quad \forall v\in H^1_0(\varOmega),
\end{equation}
which for $d=3$ coincides with \eqref{SI}.
Inequality \eqref{PI} is valid for any spatial dimension $d$, while \eqref{SI} and \eqref{GN} are valid for the spatial dimensions $1\le d\le 3$, which is the range of interest for this paper.

In the remainder of the section, we state and prove some lemmata that will be instrumental in closing the arguments and proving rigorously a posteriori error bounds for \eqref{SP} in dimensions $1\le d\le 3$.
\begin{lemma}[bounds in the $H^{-1}$-norm]
Let $1\le d\le 3$. For $v\in L^2(\varOmega)$, $v_1\in L^\infty(\varOmega)$ and $w\in L^6(\varOmega)$ we have
\begin{equation}
\label{dualL2}
\|v\|_{H^{-1}} \le C_{\mathrm{P}}\|v\|, \qquad \|v_1 v\|_{H^{-1}} \le C_{\mathrm{P}}\|v_1\|_{L^\infty}\|v\|,
\end{equation}
and
\begin{equation}
\label{dualsq}
\||w|^2\|_{H^{-1}} \le C_{\mathrm{S}} \|w\|_{L^6}^{\frac12} \|w\|^{\frac32}.
\end{equation}
Moreover, for $v\in L^2(\varOmega)$ and $v_2\in L^3(\varOmega)$ we have
\begin{equation}
\label{dualL3}
\|v_2 v\|_{H^{-1}} \le C_{\mathrm{S}} \|v_2\|_{L^3} \|v\|.
\end{equation}
\end{lemma}
\begin{proof}
Since
\begin{equation*}
\|v\|_{H^{-1}} = \sup_{\substack{\varphi\in H^1_0(\varOmega)\\ \|\nabla\varphi\|=1}} |\langle v,\varphi\rangle|,
\end{equation*}
estimates \eqref{dualL2} follow directly from the Cauchy--Schwarz inequality and the Poincar\'e inequality \eqref{PI}.

To prove \eqref{dualsq} we first write $|w|^2=|w|^{\frac32}|w|^{\frac12}$. Applying H\"older's inequality with $\frac{1}{\frac{4}3} + \frac{1}{12} + \frac{1}6=1$, we obtain
\begin{equation*}
|\langle |w|^2,\varphi\rangle| \le \||w|^{\frac32}\|_{L^{4/3}}\,\||w|^{\frac12}\|_{L^{12}}\,\|\varphi\|_{L^6} = \|w\|^{\frac32}\,\|w\|_{L^6}^{\frac12}\,\|\varphi\|_{L^6}.
\end{equation*}
Hence, from the Sobolev inequality \eqref{SI} we deduce
\begin{equation*}
|\langle |w|^2,\varphi\rangle| \le C_{\mathrm{S}} \|w\|^{\frac32}\,\|w\|_{L^6}^{\frac12}\,\|\nabla\varphi\|,
\end{equation*}
from which we immediately obtain \eqref{dualsq}.

Finally, H\"older's inequality with $\frac{1}3 + \frac{1}2 + \frac{1}6=1$, and the Sobolev inequality \eqref{SI} give
\begin{equation*}
|\langle v_2 v,\varphi\rangle| \le \|v_2\|_{L^3}\|v\|\|\varphi\|_{L^6} \le C_{\mathrm{S}}\|v_2\|_{L^3}\|v\|\|\nabla\varphi\|,
\end{equation*}
which in turn gives \eqref{dualL3}.
\end{proof}

We finish the section by proving a computable upper bound for the $H^1_0$-norm of the wavefunction $u$. As in the case of the NLS equation \cite{KK}, this estimate is necessary in the a posteriori error analysis of the next section. To be able to include also $d=3$ in our analysis, we derive a computable bound for $u$ in the $L^6$-norm.
\begin{lemma}[computable bounds for $u,\V$]\label{aprioriLem}
For $1\le d\le 3$ and $t\in[0,T]$, the solution $(u,\V)$ of \eqref{SP} satisfies
\begin{equation}
\label{gradv}
\|\nabla\V(t)\|^2 \le C\, \|u_0\|^{4-\frac d3}\, \|\nabla u(t)\|^{\frac d3}
\end{equation}
and
\begin{equation}
\label{gradu}
\|\nabla u(t)\| \le G(u_0) \quad\text{with}\quad G(u_0) := \begin{cases} \big( \|\nabla u_0\|^2 + \kappa\, \|\nabla u_0\|^{\frac d3} \big)^{\frac12}, & \beta\le 0, \\[3pt] \big( \|\nabla u_0\|^{2-\frac d3} + \kappa \big)^{\frac{3}{6-d}}, & \beta> 0, \end{cases}
\end{equation}
where $\kappa := C\,\frac{\alpha|\beta|}{\ep^2}\, \|u_0\|^{4-\frac d3}$. In particular,
\begin{equation}
\label{L6u}
\|u(t)\|_{L^6} \le C_{\mathrm{GN}}\, \|u_0\|^{1-\frac d3}\, G(u_0)^{\frac d3}.
\end{equation}
\end{lemma}
\begin{proof}
Taking the inner product of the second equation of \eqref{SP} with $\V$ and using \eqref{dualsq}, the Gagliardo--Nirenberg inequality \eqref{GN} and \eqref{MC}, we obtain
\begin{equation*}
\|\nabla\V\|^2 = -\langle |u|^2,\V\rangle \le \||u|^2\|_{H^{-1}}\|\nabla\V\| \le C_{\mathrm{S}}\|u\|_{L^6}^{\frac12}\|u\|^{\frac32}\|\nabla\V\| \le C\|\nabla u\|^{\frac d6}\|u_0\|^{2-\frac d6}\|\nabla\V\|,
\end{equation*}
which gives \eqref{gradv}. If $\beta\le0$, the energy conservation \eqref{EC} and \eqref{gradv} give 
$$\|\nabla u(t)\|^2\le\mathfrak{E}(0) = \|\nabla u_0\|^2+\frac{\alpha|\beta|}{\ep^2}\|\nabla\V(0)\|^2\le\|\nabla u_0\|^2+\kappa\|\nabla u_0\|^{\frac d3},$$
which is \eqref{gradu} in this case. If $\beta>0$, they give 
$$\|\nabla u(t)\|^2 = \mathfrak{E}(0)+\frac{\alpha\beta}{\ep^2}\|\nabla\V(t)\|^2 \le \|\nabla u_0\|^2+\kappa\|\nabla u(t)\|^{\frac d3}.$$ 
Then \eqref{gradu} is obvious if $\|\nabla u(t)\|\le\|\nabla u_0\|$; otherwise, dividing by $\|\nabla u(t)\|^{\frac d3}$, we get 
$$\|\nabla u(t)\|^{2-\frac d3}\le\|\nabla u_0\|^{2}\,\|\nabla u(t)\|^{-\frac d3}+\kappa\le\|\nabla u_0\|^{2-\frac d3}+\kappa,$$
 which is again \eqref{gradu}. Finally, \eqref{L6u} follows from \eqref{GN}, \eqref{MC} and \eqref{gradu}.
\end{proof}

\section{A Posteriori Error Analysis for the Time-Discrete Scheme}\label{SecTD}
 \subsection{Relaxation Crank--Nicolson Method}
 We consider a partition $0=: t_0 <t_1< \ldots < t_n < \ldots < t_N := T$ of $[0,T]$ and let $k_n = t_{n+1} - t_n$ and $I_n= (t_n, t_{n+1}], \ 0 \le n \le N-1$, denote the variable time-steps and subintervals of $[0,T]$, respectively. Let also $k=\max_{0\le n\le N-1} k_n$. 

The second-order-in-time relaxation Crank--Nicolson scheme for \eqref{SP} is defined as follows: For $0\le n\le N-1$, we seek approximations $U^{n+1}, \Vsc^{\nph} \in H^{1}_0(\varOmega)$ and $\Phi^\nph\in L^2(\varOmega)$ to $u(\cdot, t_{n+1})$, $\V(\cdot, t_\nph)$ and $\phi(\cdot, t_\nph)$, respectively (see also \eqref{SPrelax} below), such that
\begin{equation}
\label{MGN}
\left\{\begin{aligned}
& \bar{\partial} U^n - \frac{\ii\ep}{2\alpha^2} \D U^\nph  + \frac{\ii\beta}{\ep\alpha} \Vsc^\nph U^\nph = 0 \\
& \D \Vsc^{\nph}= \Phi^\nph \\
& \frac{k_{n-1}}{k_n + k_{n-1}} \Phi^\nph = |U^n|^2 - \frac{k_n}{k_n + k_{n-1}} \Phi^\nmh
\end{aligned}\right.
\end{equation}
with 
\begin{equation*}
\bar{\partial} U^n :=\frac{U^{n+1} - U^n}{k_n}, \quad t_\nph = \frac{t_n + t_{n+1}}{2}, \quad  U^\nph = \frac{U^{n+1} + U^n}{2} . 
\end{equation*}
The scheme is initialized at $n=0$; in particular we take $U^0 = u_0, \ k_{-1} = k_0$. The main question is how to choose $\Phi^{-\frac12}$. Although a natural choice would be $\Phi^{-\frac12} = |u_0|^2$, it is observed numerically that $\Phi^\nph$ is only a first-order approximation in time to $\phi(\cdot, t_\nph)$ with this choice \cite{AKKM, Zouraris}.  To overcome this issue, we use the following modification, \cite{AKKM, Zouraris}: we first set  $\Phi^{-\frac12}_{\mathrm{old}} = |u_0|^2$ and use the scheme \eqref{MGN} for $n=0$ with $\Phi^{-\frac12}_{\mathrm{old}}$ in place of $\Phi^{-\frac12}$, to compute intermediate  approximations $\tilde{\Vsc}^{\frac12}$ and  $\tilde{U}^1$. Then the actual $\Phi^{-\frac12} $ is calculated as
\begin{equation*}
\Phi^{-\frac12}  = \frac32 |U^0|^2 - \frac12 |\tilde{U}^1|^2.
\end{equation*}
As was observed numerically in \cite{AKKM}, this initialization gives second-order accuracy in time for both $U^n$ and $\Phi^\nph$. For further details we refer to \cite{AKKM}. Alternative initializations also work; see, e.g., \cite{Zouraris}.

The idea behind the scheme \eqref{MGN} has been thoroughly discussed in \cite{AKKM}; see also \cite{Besse2}. We briefly explain it here as well. The continuous SPS \eqref{SP} can equivalently be written as 
\begin{equation}
\label{SPrelax}
\left\{\begin{aligned}
&u_t-\frac{\ii\ep}{2\alpha^2}\D u +\frac{\ii\beta}{\ep\alpha} \V u=0,    &&\quad\mbox{in ${\varOmega}\!\times\! (0,T)$,}& \\
&\D\V =  \phi,   &&\quad\mbox{in ${\varOmega}\!\times\! (0,T)$,}&\\
&\phi = |u|^2,   &&\quad\mbox{in ${\varOmega}\!\times\! (0,T)$,}&
\end{aligned}\right.
\end{equation}
 where the function $\phi$ is the relaxation variable. We next approximate the first equation of \eqref{SPrelax} by the Crank--Nicolson scheme, while the approximation for $\phi(t_{n+\frac{1}2})$ is obtained by linearly extrapolating from $|u(t_n)|^2$ and the approximation of $\phi(t_{n-\frac{1}2})$. This leads naturally to the numerical scheme \eqref{MGN}. We note that scheme \eqref{MGN} has two main advantages: (i) it is linear in the unknown $U^{n+1}$, but still implicit with respect to the Laplacian, hence maintaining stability, and (ii) it satisfies discrete analogues of the mass and energy conservation laws, \cite{AKKM, Besse, Besse2}.

\subsection{Time-Reconstruction}\label{timerec}
In this subsection, we define the time-reconstruction and discuss its properties. We begin with the interpolants that are needed for its definition. For $t\in I_n$, we first define the piecewise linear interpolant between $U^n$ and $U^{n+1}$, $0\le n\le N-1$:
\begin{equation}
\label{Unit}
U(t) = \ell_0^n(t) U^n + \ell_1^n(t) U^{n+1},
\end{equation}
 with
$$  \ell_0^n(t) = \frac{t_{n+1}- t}{k_n}, \quad \ell_1^n(t) = \frac{t-t_n}{k_n}.$$
For the a posteriori error analysis that will follow, we also need an interpolant for $\V$ that will be defined for every $t$. A complication here is that the approximations for $\V$ are defined on the staggered time grid $t_{n+\frac12},$ and some care will be required in defining approximations of $\V$ on $t_n$. Define
\begin{equation}
\label{apprVn}
\begin{gathered}
\D V^0 = |U^0|^2, \quad V^0=0 \ \text{on}\ \partial\varOmega; \qquad V^1:=2\Vsc^{\frac12}-V^0, \\
V^{n+1}:=\Vsc^\nph+\dfrac{k_n}{k_{n-1}+k_n}(\Vsc^\nph-\Vsc^\nmh),\quad 1\le n\le N-1
\end{gathered}
\end{equation}
as an approximation to $\V$ on the time nodes $t_n.$

Now we define the two linear interpolants
\begin{align}
 & V(t) = \ell_0^n(t) V^n + \ell_1^n(t) V^{n+1}, \label{Vint1}
  \\
 &\Vsc(t)=\Vsc^\nph+\dfrac2{k_n}(t-t_{n+\frac12})(\Vsc^\nph-V^n).  \label{Vint2}
\end{align}
Both interpolants $V(t)$ and $\mathcal{V}(t)$ will be used in the analysis. 
 Note the following:
 \begin{itemize}
 \item[(i)] For $t\in I_n$,  $V(t)$  is the  linear interpolant between $V^n$ and $V^{n+1}$, while $\Vsc(t)$ is the linear interpolant between $V^n$ and $\Vsc^{n+1}:=2\Vsc^{n+\frac12}-V^n.$
 \item[(ii)] $V^{n+\frac12}{}:=\dfrac{V^{n+1}+V^n}2\ne \Vsc^\nph$; however, both are expected to be second-order approximations to $\V(t_{n+\frac12})$, and hence their difference is expected to be of second order.
 \item[(iii)] $\Vsc(t)$ agrees with the numerical solution $\mathcal{V}^{n+\frac{1}2}$ on $t_{n+\frac{1}2},$ but it is not continuous at the nodes $t_n$; this is why we also define $V(t)$.  We use $\Vsc(t)$ in the definition of the reconstruction of $U(t)$, so that the reconstruction of $U(t)$ will have the desired properties, cf.\ Proposition~\ref{recprop}. On the other hand, $V(t)$ is continuous and it is defined directly through the nodal values $V^n$. This is the approximation of $\V$ for which we derive the error estimates. 
 \end{itemize}

\begin{remark}[Avoiding unstable behavior]
One could think of $V^{n+1}=2\Vsc^\nph-V^n$ as an obvious way to define the numerical approximation of $\V$	on the time nodes $t_{n}.$ However, that would involve extrapolating from extrapolated values, and was seen to lead to unstable behavior. An early form of this discussion was present in \cite{AKKM}.
\end{remark}

We now proceed to define the time-reconstruction. To this end, we further define the linear interpolant  $\I_\nph(\Vsc U)$ of $\Vsc U$ at the nodes $t_n$ and $t_\nph$, 
\begin{equation}
\label{VUint}
\I_\nph(\Vsc U)(t) = \Vsc^\nph U^\nph + \frac{2}{k_n}(t-t_\nph) (\Vsc^\nph U^\nph - V^n U^n).
\end{equation}
The \emph{time-reconstruction} $\hU(t)$ of $U$ is then defined, for $t\in I_n$, by 
\begin{equation}
\label{TR}
\hU(t):= U^n + \frac{\ii\ep}{2\alpha^2}\int_{t_n}^t \D U(s) ds - \frac{\ii\beta}{\ep\alpha}\int_{t_n}^t \I_\nph(\Vsc U) (s) ds.
\end{equation}
Note that the reconstruction $\hU$ defined in \eqref{TR} coincides with the Crank--Nicolson reconstruction defined in \cite{Kyza} (see also \cite{KK1}) for the linear Schr\"odinger equation, with the piecewise linear function $\Vsc$ as potential. We assume that $\hU$ is as regular as the analysis of this section requires. This is not a restriction for the results of the paper: for the fully discrete scheme, which is the one used in practice, no such assumption on the reconstruction is needed. The purpose of the present section is to introduce the main ideas and tools of the analysis, which are then used in the even more technical fully discrete case.

Using the form of $\I_\nph$, we obtain 
\begin{align}
\label{TR1}
\hat{U}(t) & = U^n + \frac{\ii\ep}{4\alpha^2}(t-t_n)\D\left(U(t)+U^n\right) \\ 
& - \frac{\ii\beta}{\ep\alpha}\left((t-t_n)\Vsc^{n+\frac12}U^{n+\frac12} + \frac{1}{k_n}(t-t_n)(t-t_{n+1})(\Vsc^{n+\frac12}U^{n+\frac12} - V^n U^n) \right). \notag
\end{align}
\begin{proposition}[properties of the time-reconstruction] \label{recprop} The time-reconstruction \eqref{TR1} satisfies
$\hat{U}(t^+_n) = U^n$ and $\hat{U}(t_{n+1}) = U^{n+1}$, $0\le n\le N-1$; in particular, $\hat U$ is a time-continuous function. Moreover, the difference $\hat U-U$ can be expressed as 
$$( \hat{U} - U) (t) = -\frac{\ii}{2}(t-t_n)(t_{n+1}-t)\left(\frac{\ep}{2\alpha^2} \D \bar{\partial}U^n - \frac{2{\beta}}{{\alpha}\ep k_n} (\Vsc^{n+\frac12}U^{n+\frac12} - V^n U^n)\right);$$
i.e., $\hat U-U$ is expected to be second-order accurate.
\end{proposition}
\begin{proof}
The first one holds trivially, while the second one is derived using the first equation of the scheme \eqref{MGN}, 
\begin{equation*}
 \hat{U}(t_{n+1}) = U^n + \frac{\ii\ep}{2\alpha^2} k_n \D U^\nph - \frac{\ii\beta k_n}{\ep\alpha} \Vsc^\nph U^\nph  = U^{n+1}.
\end{equation*}
To prove the last property, we use \eqref{Unit} and  \eqref{TR1}, and we notice that 
\begin{equation*}
U^n - U(t) = -(t-t_n) \bar{\partial} U^n = -(t-t_n)\left(\frac{\ii\ep}{2\alpha^2}\D U^\nph - \frac{\ii\beta}{\ep\alpha}\Vsc^\nph U^\nph\right),
\end{equation*}
where for the last equality we have used the numerical scheme \eqref{MGN}. Hence 
\begin{equation*}
\begin{aligned}
(\hU - U)(t) = {}& - \frac{\ii\ep}{2\alpha^2} (t-t_n)\D U^\nph + \frac{\ii\ep}{4\alpha^2}(t-t_n)\D(U(t)+U^n) \\
& - \frac{\ii\beta}{\ep\alpha k_n} (t-t_n)(t-t_{n+1}) ( \Vsc^\nph U^\nph - V^n U^n),
\end{aligned}
\end{equation*}
which in turn, after some algebra, gives the desired result.  
\end{proof}
 
\subsection{Residuals \& the Error Equations}
We define the residuals $\hat{r}_1, \hat{r}_2$ as follows:
\begin{equation}
\label{residuals12}
\begin{aligned}
& \hat{r}_1 := \D V -  |\hat{U}|^2 \text{ in } I_n, \\
& \hat{r}_2 :=  \partial_t \hat{U} - \frac{\ii\ep}{2\alpha^2} \D \hat{U} +\frac{\ii\beta}{\ep\alpha} \Vsc\hat{U} \text{ in }I_n.
\end{aligned}
\end{equation}
In other words, the residuals tell us how much the continuous reconstruction $\hU$ and the piecewise linear interpolant $V$ fail to satisfy the exact SPS.

Differentiating \eqref{TR} with respect to time, we get 
\begin{equation*}
\partial_t \hU = \frac{\ii\ep}{2\alpha^2} \D U - \frac{\ii\beta}{\ep\alpha} \I_\nph(\Vsc U).
\end{equation*}
Hence, $\hat{r}_2$ can also be written as 
\begin{align*}
\hat{r}_2 & =  \frac{\ii\ep}{2\alpha^2} \D(U-\hU) + \frac{\ii\beta}{\ep\alpha}(\Vsc\hU - \I_\nph(\Vsc U)) \\
& =  \frac{\ii\ep}{2\alpha^2} \D(U-\hU) + \frac{\ii\beta}{\ep\alpha}(\Vsc(\hU - U) + (\Vsc U- \I_\nph(\Vsc U))),
\end{align*}
showing that $\hat{r}_2$ is expected to be of second-order accuracy in time. Furthermore, $\hat{r}_1$ is also expected to be second-order accurate in time, since $V$ is a second-order approximation to $\V$, $U$ is a second-order approximation to $u$, and $f(z)=|z|^2$ is a locally Lipschitz function. Now, using the definitions of $\hat{r}_1$ and $\hat{r}_2$, we obtain 
\begin{align}
& \D V =  |u|^2 - \left( |u|^2 - |\hat{U}|^2 \right) + \hat{r}_1, \label{IE1a}\\
& \partial_t\hat{U} - \frac{\ii\ep}{2\alpha^2}\D \hat{U} + \frac{\ii\beta}{\ep\alpha} \V \hat{U} = \hat{r}_2 +\frac{\ii\beta}{\ep\alpha}(V-\Vsc)\hat{U}+ \frac{\ii\beta}{\ep\alpha}(\V-V)\hat{U}. \label{IE2a}
\end{align}
 Subtracting \eqref{IE2a} from the first equation of \eqref{SP} and \eqref{IE1a} from the second equation of \eqref{SP}, we obtain, respectively,
 \begin{equation}
 \label{EE}
 \begin{aligned}
 \partial_t (u-\hat{U}) - \frac{\ii\ep}{2\alpha^2}\D(u-\hat{U})+ \frac{\ii\beta}{\ep\alpha} \V (u-\hat{U}) & = - \hat{r}_2-\frac{\ii\beta}{\ep\alpha}(V-\Vsc)\hat{U} - \frac{\ii\beta}{\ep\alpha}(\V-V)\hat{U}, \\
 \D(\V-V) & = \left( |u|^2 - |\hU|^2 \right) - \hat{r}_1 \\
\end{aligned}
 \end{equation}
 in $I_n, \ 0\le n\le N-1$. 
 
 Let $e_\V = \V-V$ and $\hat{e}_u=u-\hU$. Taking the inner product with $\hat{e}_u$ and then real parts in the first equation of \eqref{EE} we obtain
 \begin{align*}
& \langle \partial_t \hat{e}_u, \hat{e}_u \rangle + \frac{\ii\ep}{2\alpha^2} \langle\nabla\hat{e}_u , \nabla\hat{e}_u\rangle + \frac{\ii\beta}{\ep\alpha}\langle \V\hat{e}_u, \hat{e}_u \rangle  = - \langle \hat{r}_2, \hat{e}_u\rangle -\frac{\ii\beta}{\ep\alpha} \langle (V-\Vsc) \hat{U}, \hat{e}_u\rangle- \frac{\ii\beta}{\ep\alpha} \langle (\V-V) \hat{U}, \hat{e}_u\rangle  \\
& \implies \frac12 \frac{d}{dt} \|\hat{e}_u\|^2 \le -\Rc\langle \hat{r}_2, \hat{e}_u\rangle -  \Rc\left[\frac{\ii\beta}{\ep\alpha}\langle (V-\Vsc) \hat{U}, \hat{e}_u\rangle\right]+ \frac{|\beta|}{\ep\alpha} \|\nabla e_\V\| \|\hat{U}\overline{\hat{e}_u} \|_{H^{-1}}.
\end{align*} 
Hence, by \eqref{dualL2},
\begin{equation}
\label{IE2}
\dfrac12\frac{d}{dt}\|\hat{e}_u(t)\|^2 \le \left[\|\hat{r}_2(t)+\frac{\ii\beta}{\ep\alpha}(V(t)-\Vsc(t)) \hat{U}(t)\| + \frac{C_{\mathrm{P}}|\beta|}{\ep\alpha}\|\nabla e_\V\| \|\hU\|_{L^\infty} \right]\|\hat{e}_u(t)\|.
\end{equation}
Similarly, taking the inner product with $e_\V$ in the second equation of \eqref{EE} we get 
\begin{align*}
\|\nabla(\V-V)\|^2 & = \langle -\left( |u|^2 - |\hat{U}|^2\right) + \hat{r}_1, \V-V \rangle \\
& \le \left(   \||u|^2 - |\hat{U}|^2\|_{H^{-1}} + \|\hat{r}_1\|_{H^{-1}} \right) \|\nabla(\V-V)\|,
\end{align*}
and therefore
\begin{equation}
\label{IE1}
\|\nabla e_\V\| \le  \||u|^2 - |\hat{U}|^2\|_{H^{-1}} + \|\hat{r}_1\|_{H^{-1}}.
\end{equation}

\subsection{A Posteriori Error Estimates}
Dividing \eqref{IE2} by $\|\hat e_u(t)\|$ and using \eqref{IE1}, we obtain
\begin{equation}
\label{IE3}
\frac{d}{dt}\|\hat{e}_u\| \le \|\hat{r}_2+\frac{\ii\beta}{\ep\alpha}(V-\Vsc)\hat{U}\| + \frac{C_{\mathrm{P}}|\beta|}{\ep\alpha} \||u|^2 - |\hat{U}|^2\|_{H^{-1}} \|\hU\|_{L^\infty}  +  \frac{C_{\mathrm{P}}|\beta|}{\ep\alpha} \|\hat{r}_1\|_{H^{-1}}  \|\hU\|_{L^\infty}.
\end{equation}
Note that $t\mapsto\|\hat e_u(t)\|$ is absolutely continuous, and that at points where it vanishes \eqref{IE3} holds trivially, since the function attains its minimum there.

Thus, it remains to estimate $\||u|^2-|\hU|^2\|_{H^{-1}}$ in terms of $\|\hat e_u\|$. This is done with the help of the next lemma. Note that the restriction $d\le 3$ enters the analysis only through the embedding in \eqref{SI}--\eqref{GN}.
\begin{lemma}[estimation of $\||u|^2-|\hU|^2\|_{H^{-1}}$]\label{densLem}
Let $1\le d\le 3$ and $t\in[0,T]$. Then
\begin{equation}
\label{dens}
\||u(t)|^2-|\hU(t)|^2\|_{H^{-1}} \le \Big( C\big(\|u_0\|^{1-\frac d3}G(u_0)^{\frac d3}+\|\hU(t)\|_{L^6}\big)^{\frac12}\,\|\hat e_u(t)\|^{\frac12} + 2C_{\mathrm{P}}\|\hU(t)\|_{L^\infty}\Big)\,\|\hat e_u(t)\|.
\end{equation}
\end{lemma}
\begin{proof}
Since $|u|^2-|\hU|^2=|\hat e_u|^2+2\Rc(\bar{\hU} \hat e_u)$, the estimates \eqref{dualsq} and \eqref{dualL2} give
\begin{equation*}
\||u|^2-|\hU|^2\|_{H^{-1}} \le C_{\mathrm{S}}\|\hat e_u\|_{L^6}^{\frac12}\|\hat e_u\|^{\frac32} + 2C_{\mathrm{P}}\|\hU\|_{L^\infty}\|\hat e_u\|,
\end{equation*}
and \eqref{dens} follows, because $\|\hat e_u\|_{L^6}\le\|u\|_{L^6}+\|\hU\|_{L^6}\le C_{\mathrm{GN}}\|u_0\|^{1-\frac d3}G(u_0)^{\frac d3}+\|\hU\|_{L^6}$ in view of Lemma~\ref{aprioriLem}.
\end{proof}
\begin{remark}[the space dimension $d=3$]
In \eqref{dens} the difference $|u|^2-|\hU|^2$ is measured in the $H^{-1}$-norm. This is all that is needed in \eqref{IE1}, since we have additional regularity due to the Poisson equation in \eqref{SP}; compare with the $L^2$-theory of \cite{Castella} and with the $H^1$-conditional stability used in \cite{Lubich} for splitting methods. If instead the $L^2$-norm of $|u|^2-|\hU|^2$ is used, as for the cubic NLS equation \cite{KK}, then the term $\||\hat e_u|^2\|=\|\hat e_u\|_{L^4}^2$ has to be controlled through the Gagliardo--Nirenberg inequality, and this restricts the analysis to $d=1,2$.
\end{remark}
Since $\|\hat e_u(t)\|\le\|u_0\|+\|\hU(t)\|$ by the mass conservation \eqref{MC}, Lemma~\ref{densLem} gives $\||u|^2-|\hU|^2\|_{H^{-1}}\le\Hf(\hU,u_0;t)\,\|\hat e_u\|$, where
\begin{equation}
\label{defH}
\Hf(\hU, u_0; t) := C\left( \|u_0\|^{1-\frac d3}G(u_0)^{\frac d3} + \|\hU(t)\|_{L^6} \right)^{\frac12}   \left( \|u_0\| + \|\hU(t)\|\right)^{\frac12}  + 2C_{\mathrm{P}} \|\hU(t)\|_{L^\infty}.
\end{equation}
Hence, \eqref{IE3} and \eqref{IE1} become
\begin{align}
\frac{d}{dt}\|\hat{e}_u\|  \le {}& \frac{C_{\mathrm{P}}|\beta|}{\ep\alpha} \Hf(\hU, u_0; t) \|\hU(t)\|_{L^\infty}  \|\hat{e}_u\| 
+ \frac{C_{\mathrm{P}}|\beta|}{\ep\alpha} \|\hU(t)\|_{L^\infty} \|\hat{r}_1(t)\|_{H^{-1}} \notag \\
& + \|\hat{r}_2(t)+\frac{\ii\beta}{\ep\alpha}(V(t)-\Vsc(t))\hat{U}(t)\|, \label{IE11} \\
\|\nabla e_\V(t)\| \le {}& \Hf(\hU, u_0; t) \|\hat{e}_u\|  + \|\hat{r}_1(t)\|_{H^{-1}}, \label{IE12}
\end{align}
respectively. Applying Gronwall's inequality yields the following result.
\begin{theorem}[a posteriori error estimates] 
 For $1\le d\le 3$ and $t\in I_n, \ 0\le n\le N-1$, let 
\begin{align}
\label{etaU}
&\eta(t):= \exp\left( \frac{C_{\mathrm{P}}|\beta|}{\ep\alpha} \int_{t_n}^t \Hf(\hU, u_0; \tau) \|\hU(\tau)\|_{L^\infty} d\tau\right) \\
& \quad \times \left(\|(u-\hU)(t_n)\|+   
\int_{t_n}^t\left(\frac{C_{\mathrm{P}}|\beta|}{\ep\alpha} \|\hU(\tau)\|_{L^\infty} \|\hat{r}_1(\tau)\|_{H^{-1}} + \|\hat{r}_2(\tau)+\frac{\ii\beta}{\ep\alpha}(V(\tau)-\Vsc(\tau))\hat{U}(\tau)\|  \right) d\tau      \right).\notag
\end{align}
Then the following local a posteriori error estimates are valid:
\begin{align}
& \|(u - \hU)(t)\| \le \eta(t), \label{apostU} \\
& \|\nabla(\V-V)(t)\| \le \Hf(\hU, u_0; t)  \eta(t) + \|\hat{r}_1(t)\|_{H^{-1}}. \label{apostV}
\end{align}
In addition, since $(u-\hU)(0) = 0$, the following global a posteriori error estimates hold true for $1\le m\le N$:
\begin{align}
\sup_{0\le t\le t_m}\|(u - \hU)(t)\| \le {}& \exp\left( \frac{C_{\mathrm{P}}|\beta|}{\ep\alpha} \int_{0}^{t_m} \Hf(\hU, u_0; \tau) \|\hU(\tau)\|_{L^\infty} d\tau\right) \label{globapostUsd} \\
& \hspace{-0.5cm} \times \int_{0}^{t_m}\left(\frac{C_{\mathrm{P}}|\beta|}{\ep\alpha} \|\hU(\tau)\|_{L^\infty} \|\hat{r}_1(\tau)\|_{H^{-1}} + \|\hat{r}_2(\tau)+\frac{\ii\beta}{\ep\alpha}(V(\tau)-\Vsc(\tau))\hat{U}(\tau)\|  \right) d\tau, \notag \\
\sup_{0\le t\le t_m}\|\nabla(\V-V)(t)\| \le {}& \sup_{0\le t\le t_m}\Hf(\hU, u_0; t)\, \exp\left( \frac{C_{\mathrm{P}}|\beta|}{\ep\alpha} \int_{0}^{t_m} \Hf(\hU, u_0; \tau) \|\hU(\tau)\|_{L^\infty} d\tau\right) \label{globapostVsd} \\
& \hspace{-0.5cm} \times \int_{0}^{t_m}\left(\frac{C_{\mathrm{P}}|\beta|}{\ep\alpha} \|\hU(\tau)\|_{L^\infty} \|\hat{r}_1(\tau)\|_{H^{-1}} + \|\hat{r}_2(\tau)+\frac{\ii\beta}{\ep\alpha}(V(\tau)-\Vsc(\tau))\hat{U}(\tau)\|  \right) d\tau \notag \\
& + \sup_{0\le t\le t_m}\|\hat{r}_1(t)\|_{H^{-1}}. \notag
\end{align}
\end{theorem}
\begin{remark}[local estimates \eqref{apostU} and \eqref{apostV}]
\label{RemLocal}
Estimates \eqref{apostU} and \eqref{apostV} are local in time, and hence more appropriate than \eqref{globapostUsd} and \eqref{globapostVsd} for the design of efficient adaptive algorithms; cf., e.g., \cite{CGKM, KM}. Note that the term $\|(u-\hU)(t_n)\|$, which enters \eqref{apostU} and \eqref{apostV} through $\eta$, cf.\ \eqref{etaU}, comes from the previous time interval, where it has already been estimated. For example, if the adaptive algorithm guarantees that the estimator in $I_{n-1}$ is below a given tolerance $\mathrm{TOL}$, then $\mathrm{TOL}$ can replace $\|(u-\hU)(t_n)\|$ in \eqref{apostU} and \eqref{apostV}.
\end{remark}
\subsection{Improved A Posteriori Estimates}
\leavevmode Using \eqref{apostU}, we can now improve the estimates of the previous subsection and, in particular, the exponential term. This process is similar to the one we followed in \cite{KK} for the one-dimensional case of the NLS equation; here it applies to all $1\le d\le3$. Indeed, we now use \eqref{apostU}, instead of the mass conservation, to bound the factor $\|\hat e_u(t)\|^{\frac12}$ in \eqref{dens}. Then \eqref{IE11} and \eqref{IE12} hold with $\Hf(\hU,u_0;t)$ replaced by
\begin{equation*}
\Kc(\hU, u_0; t) := C \left( \|u_0\|^{1-\frac d3}G(u_0)^{\frac d3} + \|\hU(t)\|_{L^6}\right)^{\frac12} \eta(t)^{\frac12} + 2C_{\mathrm{P}}\|\hU(t)\|_{L^{\infty}}.
\end{equation*}
Thus, Gronwall's inequality yields the following improved estimates. 
\begin{theorem}[improved a posteriori estimates]
\label{sdImprApost}
For $t\in I_n, \ 0\le n\le N-1$, let 
\begin{align*}
\vartheta(t)& :=\exp\left( \frac{C_{\mathrm{P}}|\beta|}{\ep\alpha} \int_{t_n}^t \Kc(\hU, u_0;\tau)\|\hU(\tau)\|_{L^\infty} \, d\tau   \right) \\
& \times \left(\|(u-\hU)(t_n)\| + \int_{t_n}^t \left(\frac{C_{\mathrm{P}}|\beta|}{\ep\alpha} \|\hU(\tau)\|_{L^\infty} \|\hat{r}_1(\tau)\|_{H^{-1}} + \|\hat{r}_2(\tau)+\frac{\ii\beta}{\ep\alpha}(V(\tau)-\Vsc(\tau))\hat{U}(\tau)\|\right) d\tau\right).
\end{align*}
Then the following a posteriori error estimates are valid for $1\le d\le 3$:
\begin{align}
& \|(u-\hU)(t)\| \le \vartheta(t), \label{apostU1d} \\
& \|\nabla(\V-V)(t)\| \le \Kc(\hU, u_0;t) \vartheta(t) + \|\hat{r}_1(t)\|_{H^{-1}}. \label{apostV1d}
\end{align}
Moreover, since $(u-\hU)(0) = 0$, global estimates analogous to \eqref{globapostUsd}--\eqref{globapostVsd} hold as well, where $\Hf$ is replaced by $\Kc$.
\end{theorem}
 \begin{remark}[why are \eqref{apostU1d} and \eqref{apostV1d} improved estimates?]
 Since $\eta(t)$ is of the order of the residuals, we have $\Kc(\hU,u_0;t)=2C_{\mathrm{P}}\|\hU(t)\|_{L^\infty}+O(\eta(t)^{\frac12})$. Hence, up to higher order terms, the exponent in $\vartheta$ is $\frac{2C_{\mathrm{P}}^2|\beta|}{\ep\alpha}\int_{t_n}^t\|\hU(\tau)\|^2_{L^\infty}\,d\tau$; it involves only the reconstruction $\hU$, whereas the exponent in $\eta$ involves the computable quantity $G(u_0)$ as well; cf. \eqref{gradu} for the definition of $G(u_0)$.
 \end{remark}
 
 \section{Fully Discrete Scheme}\label{SecFD}
 In this section we introduce the fully discrete scheme, where the spatial discretization is by conforming finite elements. The finite element spaces we introduce are allowed to change from one time-step to another. This will lead to a posteriori error estimates that can drive spatial adaptivity. We begin the section by introducing some standard notation and the fully discrete scheme.
 
 \subsection{Notation \& the Method}
 We keep the same notation as in Section~\ref{SecTD} for the partition of $[0,T]$, i.e., we denote by $k_n$ and $I_n$, $0\le n\le N-1$, the variable time-steps and subintervals, respectively. For the spatial discretization,  we follow notation similar to that in \cite{KK, KK1}. More precisely,
 we let $\Th$ be a conforming, shape regular partition of $\varOmega$ consisting of elements $K$ which are either simplices or $d$-dimensional cubes. We then build real/complex finite element spaces over the mesh $\Th$, denoted by $\Vh(\Th; \mathbb{R})$ and $\Vh(\Th; \mathbb{C})$, respectively, given by
\begin{equation}
\label{femspace}
\begin{aligned}
\Vh(\Th; \mathbb{R}) & :=\left\{\Chi\in C(\bar{\varOmega})\cap H^1_0(\varOmega) :\forall K\in \Th, \  \Chi |_K \in \Pb^r(K)\right\}\!, \\
\Vh(\Th; \mathbb{C}) & :=\left\{\Chi_R + \ii \Chi_I : \Chi_R, \Chi_I \in \Vh(\Th;\mathbb{R}) \right\}\!,
\end{aligned}
\end{equation}
where $\Pb^r(K)$ denotes the space of polynomials on the element $K$ of degree $r$ if $K$ is a simplex or of degree $r$ in each variable if $K$ is a $d$-dimensional cube. Since we would like to have finite element spaces that change from one time-step to another, we need a triangulation at each time-step $n$.  More precisely, we consider a family of conforming, shape regular triangulations $\{\T_h^n\}_{n=0}^N$ of $\Om$. We additionally assume that each triangulation $\T_h^n,\, 0\le n\le N,$ is a refinement of a macro-triangulation of $\Om$ and that every two consecutive triangulations $\T_h^n$ and $\T_h^{n+1}$, $0\le n\le N-1$, are compatible. We refer to \cite{DLM,LM} for precise definitions of these properties.  
We then associate to each time-step $n$ the real and complex finite element spaces $\Vh^n(\mathbb{R}) := \Vh(\Th^n;\mathbb{R})$ and $\Vh^n(\mathbb{C}) := \Vh(\Th^n;\mathbb{C})$ over the mesh $\Th^n$,  $0\le n\le N.$

For an element $K\in\T^n_h$, we denote its boundary by $\p K$ and by $h_K$ its diameter. Let also $\underline{h}_n:=\min_{K\in\T^n_h}h_K.$ By $h_n$ we denote the local mesh-size function on $\T^n_h$, defined as 
$$h_n(x):=h_{K}\ \text{ for } K\in\T^n_h\text{ and } x\in K.$$
 
 Let  $\varSigma^n_h(K)$ be the set of internal sides of $K\in\T^n_h$ (points for $d=1$, edges for $d=2$, faces for $d=3$) and define $\varSigma^n_h:=\bigcup_{K\in\T^n_h}\varSigma^n_h(K).$ To any side $e\in\varSigma^n_h$, we associate a unit normal vector $\bm{n}_e$ to $e$ and for $x\in e$ and a function $\psi$, we define 
$$J[\nabla \psi](x):=\lim_{\delta\to 0}\Big[\nabla \psi(x+\delta\bm{n}_e)-\nabla \psi(x-\delta\bm{n}_e)\Big]\cdot\bm{n}_e.$$

With $\widehat{\T}_h^{n+1}:=\T_h^{n+1}\wedge\T_h^n$ we denote the finest common coarsening triangulation of $\T_h^{n+1}$ and $\T_h^n$, by $\widehat{h}_{n+1}$ its local mesh-size function and by $\widehat{\Vh}^{n+1}(\mathbb{C}) :=\Vh^{n+1}(\mathbb{C}) \bigcap\Vh^n(\mathbb{C}) $ its corresponding finite element space. Finally, let  $\check{\varSigma}_h^{n+1}:=\varSigma_h^{n+1}\bigcup\varSigma_h^{n},$ and for
$K\in\widehat{\T}_h^{n+1},$ let $\check{\varSigma}_K^{n+1}:=\check{\varSigma}_h^{n+1}\bigcap
K,$ where the element $K\in\widehat{\T}_h^{n+1}$ is taken to be closed.

To characterize the fully discrete scheme on (possibly) variable finite element spaces, we need to introduce two operators; namely, the $L^2$-projection operator $\Pc_h^n : L^2(\varOmega) \to \Vh^n(\mathbb{C})$ and the discrete Laplacian operator $-\Dh^n : H_0^1(\varOmega) \to \Vh^n(\mathbb{C})$, which are defined implicitly as the solutions of the following variational problems
\begin{align}
& \psi\mapsto \Pc_h^n\psi,  &&\hspace{-15mm} \langle \Pc_h^n \psi, \Chi \rangle = \langle \psi , \Chi \rangle, &\hspace{-15mm}\forall \Chi \in \Vh^n(\mathbb{R}), \label{L2pr} \\
& \psi \mapsto -\Dh^n \psi, &&\hspace{-15mm} \langle -\Dh^n \psi, \Chi \rangle = \langle \nabla \psi , \nabla \Chi \rangle, &\hspace{-15mm} \forall \Chi \in \Vh^n(\mathbb{R}). \label{DLapl}
\end{align}
Note that although the $L^2$-projection/discrete Laplacian may be complex in the above definitions, the test functions always lie in the real finite element space $\Vh^n(\mathbb{R})$.
With the notation so far, we can now define the fully discrete relaxation CNFE scheme. For $0\le n\le N-1,$ we seek approximations $\left(U^{n+1},\Vsc^{\nph},\Phi^\nph\right)$ $\in\Vh^{n+1}(\Cb)\times\Vh^{n+1}(\Rb)\times\Vh^{n+1}(\Rb)$ to $\left(u(\cdot,t_{n+1}), \V(\cdot,t_{\nph}),\phi(\cdot,t_{\nph})\right)$   such that:
  \begin{equation}
 \label{SPFD}
  \left \{\begin{aligned}
 & \frac{1}{k_n}\left( U^{n+1} - \Pro_h^{n+1} U^n \right) -  \frac{\ii\ep}{2\alpha^2} \frac12 \left(\Dh^{n+1} U^{n+1} + \Pro_h^{n+1}\Dh^n U^n \right) + \frac{\ii\beta}{\ep\alpha} \Pc_h^{n+1}\left( \Vsc^{\nph} U^{\nph} \right) = 0 \\
 & \Dh^{n+1}\Vsc^{\nph} = \Phi^\nph \\
 & \frac{k_{n-1}}{k_n + k_{n-1}} \Phi^\nph = \Pro_h^{n+1}\left( |U^n|^2 \right) - \frac{k_{n}}{k_n + k_{n-1}} \Pro_h^{n+1}\left(\Phi^\nmh\right). 
 \end{aligned}\right.
 \end{equation}
 Note that the term $\Pro_h^{n+1}\Dh^n U^n$ appears in the first equation of \eqref{SPFD} in place of $\Dh^{n+1}U^n$. This modification of the standard Crank--Nicolson--Galerkin scheme was introduced in \cite{BKM1} for the heat equation with mesh change, and it was also used in \cite{KK1,KK}; it avoids a term in the a posteriori error analysis that oscillates when the mesh changes.

 In the rest of the paper we set $\Vh^n:=\Vh^n(\mathbb{C})$ and $\widehat{\Vh}^n:=\widehat{\Vh}^n(\mathbb{C})$ for simplicity. 

 The scheme \eqref{SPFD} is initialized as in \cite[Sections~3.2 and~4.1]{AKKM}. We take $k_{-1}=k_0$ and $U^0=\Pro_h^0 u_0$. For $\Phi^{-\frac12}$ we use the modification described after \eqref{MGN}: we set $\Phi^{-\frac12}_{\mathrm{old}}:=\Pro_h^0(|u_0|^2)$, we use it in \eqref{SPFD} for $n=0$, in place of $\Phi^{-\frac12}$, to compute auxiliary approximations $\tilde{\Vsc}^{\frac12}$ and $\tilde{U}^1$, and we take $\Phi^{-\frac12} := \frac32 |U^0|^2 - \frac12 |\tilde{U}^1|^2$. For the space reconstructions below we also need an approximation $V^0\in\Vh^0(\Rb)$ of the initial potential $\V(\cdot,0)$.  As in \cite[Section~4.3]{AKKM}, we take the finite element approximation of $\V(\cdot,0)$ on the initial mesh, i.e., $V^0\in\Vh^0(\Rb)$ is defined by
 \begin{equation}
 \label{V0def}
 \Dh^0 V^0 = \Pro_h^0\big( |u_0|^2 \big), \quad\text{i.e.,}\quad \langle \nabla V^0, \nabla \Chi \rangle = - \langle |u_0|^2, \Chi \rangle \quad \forall \Chi\in\Vh^0(\Rb).
 \end{equation}
 
 \subsection{Elliptic Reconstruction}
 To obtain estimates of optimal order in the $L^\infty(L^2)$-norm,  we use the elliptic reconstruction, \cite{MN,LM,KK1}, which is the dual of the elliptic (or Ritz) projection, \cite{Ciarlet, Thomee}.
 More precisely, for $0\le n\le N$, we define the \emph{elliptic reconstruction} $\R^n\Chi_n\in H_0^1(\varOmega)$ of $\Chi_n\in \Vh^n$, as the unique solution of the following elliptic problem:
 \begin{equation}
 \label{ERecon}
 \big\langle \nabla \R^n\Chi_n, \nabla\psi \big\rangle  = \big\langle -\Dh^n \Chi_n, \psi \big\rangle, \quad\forall \psi\in H_0^1(\Om).
 \end{equation}
 In contrast to \cite{KK1}, where the potential is a given function, the potential does not enter the definition \eqref{ERecon}, because $\V$ in \eqref{SP} is unknown; the terms of the error equation that involve the potential are treated as perturbations, cf.\ $\Rs_{3,u}$ in Proposition~\ref{erreqprop}.
 
 From the definitions \eqref{ERecon} of the elliptic reconstruction and \eqref{DLapl} of the discrete Laplacian, it is straightforward to prove the following orthogonality property:
 \begin{equation}\label{othroER}
 \big\langle \nabla \left(\R^n-I\right)\Chi_n, \nabla\Psi_n \big\rangle  = 0, \quad\forall \Psi_n\in\Vh^n.
 \end{equation}

In the a posteriori error analysis below, quantities of the form $\left(\R^n-I\right)\Chi_n$ appear in various norms. For their estimation, we use residual-type error estimators, cf., e.g., \cite{AO}. To this end, for $\Chi_n\in\Vh^n$, we define the following elliptic estimators: 
 \begin{align}
& \eta_{2,\Xb^n}(\Chi_n):=\bigg\{\sum_{K\in\T_h^n}\Big(\|h_K^2(\D-\Dh^n)\Chi_n\|^2_{L^2(K)}+\|h_K^{\frac  32}J[\nabla \Chi_n]\|^2_{L^2(\p K)}\Big)\bigg\}^{\frac 12},  \label{l2ell1} \\
& \eta_{\infty, \Xb^n}(\Chi_n):=\max_{K\in\T_h^n}\bigg\{\|h_K^2(\D-\Dh^n)\Chi_n\|_{L^\infty(K)}+\|h_KJ[\nabla \Chi_n]\|_{L^\infty(\p K)}\bigg\}, \label{linfell} \\
& \eta_{H^1,\Xb^n}(\Chi_n):=\bigg\{\sum_{K\in\T_h^n}\Big(\|h_K(\D-\Dh^n)\Chi_n\|^2_{L^2(K)}+\|h_K^{\frac12}J[\nabla \Chi_n]\|^2_{L^2(\p K)}\Big)\bigg\}^{\frac12},  \label{h1ell1}
\end{align}
where $\|\cdot\|_{L^p(K)}$ and $\|\cdot\|_{L^p(\p K)}$ denote the $L^p$-norm in $K$ and on $\p K$, respectively. In the one-dimensional case, $d=1,$ the term with the discontinuities in \eqref{l2ell1}, \eqref{linfell}  and \eqref{h1ell1} vanishes. For $\Chi_{n+1}\in\Xb^{n+1}$ and $\Chi_n\in\Xb^n$, $0\le n\le N-1$, we also define
\begin{equation}
\label{l2ell2}
\begin{aligned}
\eta_{2,\widehat{\Xb}^{n+1}}(\Chi_{n+1},\Chi_n):=\bigg\{\sum_{K\in\widehat\T_h^{n+1}}\Big(&\|h_K^2\big[(\D-\Dh^{n+1})\Chi_{n+1}  -(\D-\Dh^n)\Chi_n\big]\|^2_{L^2(K)} 
\\*[0pt] &+\| h_{K}^{\frac 32}J[\nabla \Chi_{n+1}-\nabla \Chi_n]\|^2_{L^2(\check{\varSigma}_K^{n+1})}\Big)\bigg\}^{\frac 12}.
\end{aligned}
\end{equation}
In view of the above definitions, the next lemma is standard and comes from the elliptic theory. For its proof we refer, for example, to \cite{AO, Verfurth, MN,LM,NSSV} (for the case $d=1$, see also \cite{PhDKyza}).
\begin{lemma}[elliptic error estimates]
For all $\Chi_n\in\Xb^n,$ the following residual-type elliptic error estimates hold:
 \begin{align}
  & \|  \left(\R^n-I\right)\Chi_n \| \le    C_2 \eta_{2, \Xb^n}(\Chi_n),  \label{resdER1} \\
 & \| \nabla \left(\R^n-I\right)\Chi_n \| \le   C_{H^1} \eta_{H^1, \Xb^n}(\Chi_n),   \label{resdER4}\\
  & \|  \left(\R^n-I\right)\Chi_n \|_{L^\infty} \le  C_\infty (\log{{\underline h}_n})^2 \eta_{\infty, \Xb^n}(\Chi_n),  \label{resdER3} 
  \end{align}
where $C_2, C_{H^1},$ and $C_{\infty}$ depend only on $\varOmega$ and the shape regularity of the family of triangulations $\left\{ \T^n_h\right\}_{n=0}^N$. Furthermore, for all $\Chi_{n+1}\in \Xb^{n+1}$ and $\Chi_{n}\in \Xb^{n}$, $0\le n\le N-1,$ it holds
\begin{align}
  \| \left(\R^{n+1}-I\right)\Chi_{n+1} - \left(\R^n-I\right)\Chi_n \| \le   \hat{C}_2 \eta_{2, \widehat{\Xb}^{n+1}}(\Chi_{n+1},\Chi_n),  \label{resdER2}  
   \end{align}
where $\hat{C}_2$ depends only on $\varOmega$, the shape regularity of the triangulations, and the number of refinement steps necessary to pass from $\T^n_h$ to $\T^{n+1}_h.$\qed
\end{lemma}

 \subsection{Space \& Time-Space Reconstructions}
 In the rest of the paper, we adopt the same notation as in the time-discretization for simplicity. Since we use energy techniques for the derivation of the estimates, and we are now dealing with spatial discretization as well, we also need space reconstructions, \cite{MN,LM,KK1}.
To this end, we first define nodal values $V^n\in\Vh^n(\Rb)$, $0\le n\le N$, of the potential, where $V^0$ is given by \eqref{V0def}. In Section~\ref{timerec} these values were obtained from the values $\Vsc^\nph$ by extrapolation, cf.\ \eqref{apprVn}. Now $\Vsc^\nph\in\Vh^{n+1}(\Rb)$, while $\Vsc^\nmh\in\Vh^{n}(\Rb)$; hence, when elements of $\T_h^n$ are coarsened, \eqref{apprVn} would give a function that does not belong to $\Vh^{n+1}(\Rb)$. For this reason, $\Vsc^\nmh$ is first transferred to the new mesh. For $0\le n\le N-1$ and $\Chi_n\in\Vh^n(\Rb)$, let $\Pi_h^{n+1}\Chi_n\in\Vh^{n+1}(\Rb)$ be the solution of the discrete Poisson problem
\begin{equation}
\label{Transfer}
\Dh^{n+1}\,\Pi_h^{n+1}\Chi_n = \Pro_h^{n+1}\Dh^{n}\Chi_n.
\end{equation}
We set as in Section~\ref{timerec},
\begin{equation}
\label{Vnfd}
V^1 = 2\Vsc^{\frac12}-\Pi_h^{1}V^0, \qquad V^{n+1} = \Vsc^\nph + \frac{k_{n}}{k_{n-1}+k_{n}} \left( \Vsc^\nph - \Pi_h^{n+1}\Vsc^\nmh\right), \ 1\le n\le N-1.
\end{equation}
Then $V^n\in\Vh^n(\Rb)$, $0\le n\le N$, and on a mesh that does not change in time \eqref{Vnfd} coincides with the definitions of Section~\ref{timerec}.
\begin{remark}[why not the $L^2$-projection of $\Vsc^\nmh$?]
\label{RemTransfer}
In \eqref{Vnfd} one could use the $L^2$-projection of $\Vsc^\nmh$ onto the new finite element space, instead of $\Pi_h^{n+1}\Vsc^\nmh$. However, this would result in an additional term in the a posteriori error analysis, which exhibits an oscillatory behavior during mesh refinement. For further details we refer to \cite{BKM1, BKM2}.
\end{remark}
For $t\in I_n,\ 0\le n\le N-1$, we now define the linear interpolants
\begin{equation}
 \begin{aligned}
 & V(t) = \ell_0^n(t) V^n + \ell_1^n(t) V^{n+1}, \label{Vint3}\\
 &  \Vsc(t)  = \Vsc^\nph + \frac{2}{k_n}(t-t_\nph) (\Vsc^\nph  - V^n),
  \end{aligned}
 \end{equation} 
 and
 \begin{equation}
 \label{Uint2}
 U(t) = \ell_0^n(t) U^n + \ell_1^n(t) U^{n+1};
 \end{equation}
 see \eqref{Unit}--\eqref{Vint2}. Recall that $U^{n+1}$ and $\Vsc^\nph$, $0\le n\le N-1,$ are now obtained from the fully discrete scheme \eqref{SPFD}. The space reconstructions for $V$ and $U$ are then defined by
\begin{equation}
\label{SRV}
v(t) = \ell_0^n(t) \R^n V^n + \ell_1^n(t) \R^{n+1} V^{n+1}
\end{equation}
and 
\begin{equation}
\label{SRU}
\omega(t) = \ell_0^n(t) \R^n U^n + \ell_1^n(t) \R^{n+1} U^{n+1},
\end{equation}
 respectively.
 
 To obtain the a posteriori error estimates for the fully discrete scheme, we also need a time-reconstruction, as in Section~\ref{timerec}. Combining this with the idea of the elliptic reconstruction yields the time-space reconstruction
 $\hU(t)$ of $U$, which is defined as 
 \begin{equation}
 \label{TSReconU}
 \begin{aligned}
 \hU(t) := \R^n U^n & + \frac{t-t_n}{k_n}\left( \R^{n+1}\Pro_h^{n+1} U^n - \R^n U^n \right)  \\ 
 & + \frac{\ii\ep}{2\alpha^2}\int_{t_n}^t \R^{n+1} \Theta(s)\,ds - \frac{\ii\beta}{\ep\alpha} \int_{t_n}^t \R^{n+1} \Pro_h^{n+1}\I_\nph(\Vsc U)(s)\,ds 
 \end{aligned}
 \end{equation}
 with 
 \begin{align}
 & \Theta(t) :=  \ell_0^n(t) \Pro_h^{n+1} \Dh^n U^n + \ell_1^n(t) \Dh^{n+1} U^{n+1}, \label{ThetaDef}\\
 & \I_\nph(\Vsc U)(t) = \Vsc^\nph U^\nph + \frac{2}{k_n}(t-t_\nph) (\Vsc^\nph U^\nph  - V^n U^n);  \label{InterpDef}
 \end{align}
 compare with \eqref{VUint}--\eqref{TR}.
 With
 \begin{equation}
 \label{Wdef}
 W(t) := \frac{\ii\ep}{2\alpha^2} \Theta(t) - \frac{\ii\beta}{\ep\alpha} \Pro_h^{n+1}\I_\nph(\Vsc U)(t), \quad t\in (t_n, t_{n+1}],
 \end{equation}
 \eqref{TSReconU} can be written equivalently as 
 \begin{equation}
  \label{TSReconU2}
 \hU(t) = \R^n U^n + \frac{t-t_n}{k_n}\left( \R^{n+1}\Pro_h^{n+1} U^n - \R^n U^n \right) +  \int_{t_n}^t \R^{n+1} W(s)\, ds, \quad t\in I_n.
 \end{equation}
 Since $W(t)$ is the linear interpolant at $t_n$ and $t_\nph$ in $I_n$ we have 
 \begin{equation*}
 W(t_\nph) = \frac{\ii\ep}{2\alpha^2} \frac12 \left(\Dh^{n+1} U^{n+1} + \Pro_h^{n+1}\Dh^n U^n \right) - \frac{\ii\beta}{\ep\alpha} \Pro_h^{n+1}\left( \Vsc^{\nph} U^{\nph} \right).
 \end{equation*}
 Therefore, the first equation in \eqref{SPFD} can be written equivalently as 
 \begin{equation}
 \label{SPFD2}
 \frac{1}{k_n}\left( U^{n+1} - \Pro_h^{n+1} U^n \right) - W(t_\nph) = 0, \ 0\le n\le N-1.
 \end{equation}
 Note that the time-space reconstruction \eqref{TSReconU} coincides with the time-space reconstruction of \cite{KK1} for the linear Schr\"odinger equation with the piecewise linear interpolant $\Vsc$ as the time-dependent potential.  
 
 We next prove the main properties of the time-space reconstruction $\hat{U}$.
 
 \begin{proposition}[properties of the time-space reconstruction]
 The reconstruction $\hU$ satisfies $\hU(t_n^+) = \R^n U^n$ and $\hU(t_{n+1}) = \R^{n+1} U^{n+1}, \ 0\le n\le N-1$. In particular, $\hU$ is continuous in $[0,T]$. Furthermore, it satisfies
 \begin{equation}\label{Receq}
 \partial_t \hU - \frac{\ii\ep}{2\alpha^2} \R^{n+1}\Theta + \frac{\ii\beta}{\ep\alpha} \R^{n+1}\Pro_h^{n+1}\I_\nph(\Vsc U) = \frac{1}{k_n}\left( \R^{n+1}\Pro_h^{n+1} U^n -  \R^{n}U^n \right), \ t\in I_n.
 \end{equation}
 \end{proposition}
 \begin{proof}
 From the definition \eqref{TSReconU} of $\hU$ we have trivially  $\hU(t_n^+) = \R^n U^n$ and from \eqref{TSReconU2} we get 
 \begin{equation*}
 \hU(t_{n+1}) = \R^{n+1}\Pro_h^{n+1} U^n  + k_n \R^{n+1} W(t_\nph)
 \end{equation*}
 as $W(t)$ is linear in $I_n$. Hence, by using this and \eqref{SPFD2}, we get immediately 
 \begin{equation*}
 \hU(t_{n+1}) = \R^{n+1} U^{n+1}.
 \end{equation*}
 From the definition \eqref{Wdef} of $W$ and \eqref{TSReconU2}, equation \eqref{Receq} follows directly. 
 \end{proof}
  The next proposition shows that the time-reconstruction error is expected to be second-order accurate; compare it with the second part of Proposition~\ref{recprop}.
 \begin{proposition}[the difference $\hU-\omega$]
 The difference $\hU - \omega$ can be expressed as 
 \begin{equation}\label{diff1}
 \begin{aligned}
 & (\hU - \omega)(t) = -\frac12 (t_{n+1} - t) (t-t_n) \R^{n+1} \bar{\partial} W^\nph, \ t\in I_n \\
 &  = -\frac{\ii}{2 k_n} (t_{n+1} - t) (t-t_n) \R^{n+1} \left( \frac{\ep}{2\alpha^2} \left( \Dh^{n+1} U^{n+1} - \Pro_h^{n+1} \Dh^n U^n \right) - \frac{2\beta}{\ep\alpha} \Pro_h^{n+1} \left(\Vsc^\nph U^\nph - V^n U^n \right) \right),
 \end{aligned}
 \end{equation}
 where $ \bar{\partial} W^\nph := \frac{2}{k_n}\left( W(t_\nph) - W(t_n^+) \right).$
 \end{proposition}
 \begin{proof}
 From \eqref{TSReconU2} and the definition of $\omega(t)$ we get respectively,  for $t\in I_n$
 \begin{align*}
 & \partial_t \hU = \frac{1}{k_n}\left( \R^{n+1}\Pro_h^{n+1} U^n -  \R^{n}U^n \right) + \R^{n+1} W(t), \\
 & \partial_t \omega = \frac{1}{k_n} \left( \R^{n+1} U^{n+1} -  \R^n U^n \right).
 \end{align*}
 Hence, from \eqref{SPFD2} we obtain 
 \begin{equation*}
 \partial_t \left( \hU -\omega\right)(t) = \frac{1}{k_n} \left( \R^{n+1}\Pro_h^{n+1} U^n -  \R^{n+1}U^{n+1} \right) + \R^{n+1} W(t) =  \R^{n+1} \left(W(t) - W(t_\nph)\right).
 \end{equation*}
 Next, since $W$ is linear in $I_n$, we have
 \begin{equation*}
 W(t) - W(t_\nph) = (t-t_\nph) \partial_t W(t), \ t\in I_n.
 \end{equation*}
 Therefore, using that 
 \begin{equation*}
 \int_{t_n}^t (s-t_\nph)\,ds = \frac12(t-t_n)(t-t_{n+1}),
 \end{equation*}
 we obtain 
 \begin{equation*}
 (\hU - \omega)(t)  = \frac12(t-t_n)(t-t_{n+1}) \R^{n+1} \partial_t W(t), \ t\in I_n.
 \end{equation*}
 Finally, note that $\partial_t W(t) = \frac{2}{k_n}\left( W(t_\nph) - W(t_n^+) \right) = \bar{\partial} W^\nph$, from which we immediately obtain  \eqref{diff1}.
 \end{proof}
 
 \section{A Posteriori Error Control for the Fully Discrete Scheme}\label{SecFDApost}
 We split the two errors as follows:
 \begin{align}
 & e_u := u - U = \rho + \sigma + \epsilon_U, \ \text{ with } \rho := u - \hU, \ \sigma:= \hU - \omega \ \text{ and } \epsilon_U := \omega - U, \label{Uerror}\\
 & e_\V  := \V - V = \theta + \epsilon_V , \ \text{ with } \theta := \V - v, \ \epsilon_V  := v - V.  \label{Verror}
 \end{align}
For $u$, $\rho$ is the main error, while $\sigma$ is the time-reconstruction error and $\epsilon_U $ is the elliptic error. Similarly, $\theta$ is the main error for $\V$, while $\epsilon_V$ is the corresponding elliptic error.   
 
\subsection{Estimation of $\sigma,  \ \epsilon_U, \ \epsilon_V $ \& the Gradient $\nabla \epsilon_V$}
 We begin by estimating the time-reconstruction error $\sigma$. 
 \begin{proposition}[estimation of $\sigma$]
 For $0 \le n \le N-1$, the following local in time estimates hold: 
 \begin{align}
 & \max_{t_n\le t \le t_{n+1}}\!\!\! \|\sigma(t)\| \le \Eloc_{n+1}^{T,0} \ \text{ with } \ \Eloc_{n+1}^{T,0}:=\frac{k_n^2}{8}\left(\|\bar{\partial} W^\nph\| + C_2 \eta_{2, \Xb^{n+1}} (\bar{\partial} W^\nph) \right), \label{ltime0} \\
 & \max_{t_n\le t \le t_{n+1}}\!\!\! \|\sigma(t)\|_{L^6}  \le \Eloc_{n+1}^{T,\infty}\ \text{ with } \ \Eloc_{n+1}^{T,\infty}:=\frac{k_n^2}{8}\left(\|\bar{\partial} W^\nph\|_{L^6} + C\,C_\infty(\log{\underline{h}_{n+1}})^2 \eta_{\infty, \Xb^{n+1}} (\bar{\partial} W^\nph) \right), \label{ltimeL6} \\
 & \max_{t_n\le t \le t_{n+1}}\!\!\! \|\sigma(t)\|_{L^3}  \le \Big(\Eloc_{n+1}^{T,0}\, \Eloc_{n+1}^{T,\infty}\Big)^{\frac12}. \label{ltimeL3}
 \end{align}
 Consequently,  for $1\le m \le N$, we have that 
 \begin{align}
 &  \max_{0\le t \le t_m}\!\!\! \|\sigma(t)\| \le \E_m^{T,0} \ \text{ with }\ \E_m^{T,0}:=\max_{1\le n\le m} \Eloc_n^{T,0}, \label{gtime0} \\
 &  \max_{0\le t \le t_m}\!\!\! \|\sigma(t)\|_{L^6} \le \E_m^{T,\infty} \ \text{ with }\ \E_m^{T,\infty}:=\max_{1\le n\le m} \Eloc_n^{T,\infty}. \label{gtimeL6} 
 \end{align}
 \end{proposition}
 \begin{proof}
 We write 
 \begin{equation*}
 \R^{n+1} \bar{\partial} W^\nph = \bar{\partial} W^\nph + (\R^{n+1} - I ) \bar{\partial} W^\nph 
 \end{equation*}
 and the estimators follow directly from \eqref{diff1} and the elliptic reconstruction estimates \eqref{resdER1} and \eqref{resdER3}; for \eqref{ltimeL6} we use that $\|w\|_{L^6}\le C\|w\|_{L^\infty}$ for $w\in L^\infty(\varOmega)$, because $\varOmega$ is bounded, and \eqref{ltimeL3} follows from \eqref{ltime0}, \eqref{ltimeL6} and the inequality $\|w\|_{L^3}\le\|w\|^{\frac12}\|w\|_{L^6}^{\frac12}$, which is H\"older's inequality for $|w|^3=|w|^{\frac32}|w|^{\frac32}$ with the exponents $\frac43$ and $4$.
 \end{proof}
 
 We proceed now with the estimation of the elliptic errors $\epsilon_U$ and $\epsilon_V$. By the definitions \eqref{Uint2}, \eqref{SRU}, \eqref{Uerror} of $U,\ \omega, \ \epsilon_U$ and \eqref{Vint3}, \eqref{SRV}, \eqref{Verror} of $V, \ v, \ \epsilon_V$, respectively, we notice that they are similar and can be represented as 
 \begin{equation*}
 \epsilon_{\Chi} = \chi(t) - \Chi(t) \ \text{ with } \Chi(t) = \ell_0^n(t) \Chi^n + \ell_1^n(t) \Chi^{n+1} \text{ and } \chi(t) = \ell_0^n(t) \R^n \Chi^n + \ell_1^n(t)\R^{n+1}\Chi^{n+1},
 \end{equation*}
where $\Chi$ stands for $U$ or $V$, and $\chi$ for the corresponding reconstruction $\omega$ or $v$.
 \begin{proposition}[estimation of $\epsilon_\Chi$] \label{propeu}
 For $0 \le n \le N-1$, the following local in time estimates hold:
 \begin{align}
 & \max_{t_n\le t \le t_{n+1}}\!\!\! \|\epsilon_\Chi(t)\| \le C_2  \Eloc_{n+1}^{S,\Chi} \ \text{ with }\   \Eloc_{n+1}^{S,\Chi} := \max\left\{ \eta_{2, \Xb^{n+1}} (\Chi^{n+1}), \eta_{2, \Xb^{n}} (\Chi^{n})\right\}, \label{lellu} \\
 & \max_{t_n\le t \le t_{n+1}}\!\!\! \|\epsilon_\Chi(t)\|_{L^\infty} \le C_\infty  \Eloc_{n+1,\infty}^{S,\Chi} \ \text{ with }\  \Eloc_{n+1,\infty}^{S,\Chi} := \max\left\{(\log{\underline{h}_{n+1}})^2 \eta_{\infty, \Xb^{n+1}} (\Chi^{n+1}), (\log{\underline{h}_{n}})^2\eta_{\infty, \Xb^{n}} (\Chi^{n})\right\}. \label{lelluinf}
 \end{align}
 Hence,  for $1\le m \le N$, the following global estimates hold true
 \begin{align}
 & \max_{0\le t \le t_{m}}\!\!\! \|\epsilon_\Chi(t)\| \le C_2 \E_{m}^{S,\Chi} \ \text{ with } \ \E_{m}^{S,\Chi} := \max_{0\le n\le m} \eta_{2, \Xb^{n}} (\Chi^{n}), \label{gellu} \\
 & \max_{0\le t \le t_{m}}\!\!\! \|\epsilon_\Chi(t)\|_{L^\infty} \le C_\infty  \E_{m,\infty}^{S,\Chi} \ \text{ with }\ \E_{m, \infty}^{S,\Chi} := \max_{0\le n\le m} (\log{\underline{h}_{n}})^2\eta_{\infty, \Xb^{n}} (\Chi^{n}). \label{gelluinf}
 \end{align}
 \end{proposition}
 \begin{proof}
 For $t\in I_n$, we write 
 \begin{equation*}
 \epsilon_\Chi (t) = \ell_0^n(t) (\R^n-I)\Chi^n + \ell_1^n(t)(\R^{n+1} - I) \Chi^{n+1} 
 \end{equation*}
 and the estimates follow from the elliptic reconstruction estimates \eqref{resdER1} and  \eqref{resdER3}.
\end{proof}

We finish this subsection with the estimation of $\nabla \epsilon_V$.
 \begin{proposition}[estimation of $\nabla \epsilon_V$]
 For $0\le n\le N-1$, the following local estimate holds:
 \begin{equation}
 \label{loch1v}
 \sup_{t\in I_n} \|\nabla \epsilon_V\| \le C_{H^1} \Eloc^{S,V}_{n+1,H^1} \ \text{ with } \ \Eloc^{S,V}_{n+1,H^1} :=\max\left\{ \eta_{H^1, \Xb^{n}} (V^{n}), \eta_{H^1, \Xb^{n+1}} (V^{n+1}) \right\}.
 \end{equation}
 Furthermore, for $1\le m \le N$, the following global estimate holds true:
 \begin{equation}
 \label{globh1v}
 \sup_{0\le t \le t_m} \|\nabla \epsilon_V\| \le C_{H^1} \E^{S,V}_{m,H^1} \ \text{ with } \ \E^{S,V}_{m,H^1} :=\max_{0\le n\le m} \eta_{H^1 , \Xb^{n}} (V^{n}).
 \end{equation}
 \end{proposition} 
 \begin{proof}
 The proof follows the same steps as in Proposition~\ref{propeu}, but now we use estimate \eqref{resdER4} instead of \eqref{resdER1} and \eqref{resdER3}.
 \end{proof}

\subsection{Estimation of the Main Errors}
In this subsection we obtain estimates for the main errors that will be instrumental for the proof of the final a posteriori error estimates for the fully discrete scheme. We  begin with the error equation satisfied by the main error $\rho.$
\begin{proposition}[main error equation for $\rho$]\label{erreqprop}
The main error $\rho = u - \hU$ satisfies, for $t\in I_n$, the following equation
\begin{equation}
\label{mainerr0} 
\langle \partial_t \rho(t), \psi \rangle + \frac{\ii\ep}{2\alpha^2} \langle \nabla\rho, \nabla\psi \rangle + \frac{\ii\beta}{\ep\alpha} \langle \V\rho, \psi \rangle = \sum_{j=1}^5 \langle \Rs_{j,u}(t), \psi \rangle, \ \forall \psi \in H_0^1(\varOmega),
\end{equation}
where the residuals $\Rs_{j,u}$ are defined as 
\begin{align}
 \Rs_{1,u} := & - (\R^{n+1} - I) W(t) - \frac{1}{k_n} \left( \R^{n+1}\Pro_h^{n+1} U^n -  \R^{n}U^n \right) + \frac{\ii\ep}{2\alpha^2}  \ell_0^n(t) (I-\Pro_h^{n+1})\Dh^n U^n, \label{uRes1}\\
 \Rs_{2,u} := &  \left( \frac{\ii\ep}{2\alpha^2} \D - \frac{\ii\beta}{\ep\alpha}  V\right)\sigma -  \frac{\ii\beta}{\ep\alpha}  \sigma \epsilon_V, \label{uRes2}\\
 \Rs_{3,u} := & -\frac{\ii\beta}{\ep\alpha} \left( V U  - \Pro_h^{n+1} \I_\nph(\Vsc U)(t)\right) {}- \frac{\ii\beta}{\ep\alpha}\, V \epsilon_U, \label{uRes3}\\
\Rs_{4,u} := & - \frac{\ii\beta}{\ep\alpha} \epsilon_V(U + \epsilon_U), \label{uRes4}\\
\Rs_{5,u} := & - \frac{\ii\beta}{\ep\alpha}  \theta(U + \epsilon_U + \sigma). \label{uRes5}
\end{align}
\end{proposition}
\begin{proof}
From the definition \eqref{Wdef} of $W$ and \eqref{Receq} we have
\begin{align}
\partial_t \hU &=  \R^{n+1} W(t)  + \frac{1}{k_n}  \left( \R^{n+1}\Pro_h^{n+1} U^n -  \R^{n}U^n \right), \notag \\
\intertext{and since $\hU = \omega + \sigma$ and $\V=\theta+\epsilon_V +V$, we get}
\partial_t \hU + \left( -\frac{\ii\ep}{2\alpha^2} \D +\frac{\ii\beta}{\ep\alpha}  \V\right) \hU  &= \R^{n+1} W(t)  + \frac{1}{k_n}\left( \R^{n+1}\Pro_h^{n+1} U^n -  \R^{n}U^n \right) + \left( -\frac{\ii\ep}{2\alpha^2} \D +\frac{\ii\beta}{\ep\alpha}  \V\right) \omega  \notag\\
&\quad +\frac{\ii\beta}{\ep\alpha} (\theta+\epsilon_V)\sigma  + \left( -\frac{\ii\ep}{2\alpha^2} \D +\frac{\ii\beta}{\ep\alpha} V\right)\sigma. \label{Receq2}
\end{align}
Next we focus on the term $\left( -\frac{\ii\ep}{2\alpha^2} \D +\frac{\ii\beta}{\ep\alpha}  \V\right) \omega$ of \eqref{Receq2},  and we look at each of its terms separately. To that end, for the first term, using the definition \eqref{SRU} of $\omega$,  we take the $L^2$-inner product with $\psi\in H_0^1(\varOmega)$ to obtain   
\begin{align*}
 &-\frac{\ii\ep}{2\alpha^2} \langle \D\omega, \psi \rangle =   -\frac{\ii\ep}{2\alpha^2}  \ell_0^n(t) \langle \D \R^n U^n , \psi\rangle  - \frac{\ii\ep}{2\alpha^2}  \ell_1^n(t)  \langle \D \R^{n+1} U^{n+1}, \psi \rangle.
\end{align*}
Now using the definition \eqref{ERecon} of the elliptic reconstruction and the definition \eqref{ThetaDef} of $\Theta$ we get
\begin{align*}
-\frac{\ii\ep}{2\alpha^2} \langle \D\omega, \psi \rangle  = & -\frac{\ii\ep}{2\alpha^2} \langle \ell_0^n(t)\Dh^n U^n + \ell_1^n(t)\Dh^{n+1} U^{n+1}, \psi \rangle \notag \\
= &  -\frac{\ii\ep}{2\alpha^2} \langle \Theta(t), \psi \rangle -\frac{\ii\ep}{2\alpha^2}  \ell_0^n(t) \langle (I-\Pro_h^{n+1})\Dh^n U^n, \psi \rangle,  \notag
\end{align*}
whereas the definition \eqref{Wdef} of $W$ yields
\begin{align}
-\frac{\ii\ep}{2\alpha^2} \langle \D\omega, \psi \rangle = & - \langle W(t), \psi \rangle -  \frac{\ii\beta}{\ep\alpha} \langle \Pro_h^{n+1} \I_\nph(\Vsc U)(t), \psi \rangle -\frac{\ii\ep}{2\alpha^2}  \ell_0^n(t) \langle (I-\Pro_h^{n+1})\Dh^n U^n, \psi \rangle. \label{mainerr1}
\end{align}

On the other hand, using \eqref{Verror}, we have for the second term $ \frac{\ii\beta}{\ep\alpha}\V\omega$  
\begin{align*}
 \frac{\ii\beta}{\ep\alpha} \langle \V\omega, \psi \rangle  = & \frac{\ii\beta}{\ep\alpha} \langle V \omega, \psi \rangle + \frac{\ii\beta}{\ep\alpha} \langle (\theta+\epsilon_V)\omega, \psi \rangle,  \notag
 \end{align*}
 and hence invoking \eqref{Uerror} we obtain
 \begin{align}
\frac{\ii\beta}{\ep\alpha} \langle \V\omega, \psi \rangle  =  & \frac{\ii\beta}{\ep\alpha} \langle V U , \psi \rangle  + \frac{\ii\beta}{\ep\alpha} \langle V \epsilon_U , \psi \rangle + \frac{\ii\beta}{\ep\alpha} \langle \theta(U + \epsilon_U), \psi \rangle + \frac{\ii\beta}{\ep\alpha} \langle \epsilon_V(U + \epsilon_U), \psi \rangle. \label{mainerr2}
\end{align}

Therefore, combining \eqref{mainerr1} and \eqref{mainerr2} we obtain 
\begin{equation}
\label{mainerr3}
\begin{aligned}
\left \langle \left( -\frac{\ii\ep}{2\alpha^2} \D +\frac{\ii\beta}{\ep\alpha}  \V\right) \omega, \psi \right \rangle & = - \langle W(t), \psi \rangle -\frac{\ii\ep}{2\alpha^2}  \ell_0^n(t) \langle (I-\Pro_h^{n+1})\Dh^n U^n, \psi \rangle    \\
& \hspace{-1.5cm} +  \frac{\ii\beta}{\ep\alpha} \langle V U  - \Pro_h^{n+1} \I_\nph(\Vsc U)(t), \psi \rangle
+ \frac{\ii\beta}{\ep\alpha} \langle \theta(U + \epsilon_U), \psi \rangle + \frac{\ii\beta}{\ep\alpha} \langle \epsilon_V(U + \epsilon_U), \psi \rangle \\
& \hspace{-1.5cm}{}+ \frac{\ii\beta}{\ep\alpha} \langle V \epsilon_U, \psi \rangle.
\end{aligned}
\end{equation}
Now, \eqref{mainerr0} follows from \eqref{Receq2}, \eqref{mainerr3}, the Schr\"odinger equation in \eqref{SP} and the definition of $\rho$ in \eqref{Uerror}.
\end{proof}
 
The following auxiliary lemma, which provides an alternative form for $\Rs_{1,u}$, is taken from \cite[Lemma~3.1]{KK1}, to which we refer for the proof.
\begin{lemma}
The residual $\Rs_{1,u}$ in Proposition \ref{erreqprop} can be written equivalently as 
\begin{equation}
\label{Res1new}
\begin{aligned}
\Rs_{1,u} = (t-t_\nph) (I - \R^{n+1}) \bar{\partial} W^\nph & + \frac{1}{k_n}\left( (I-\R^{n+1})U^{n+1} - (I-\R^n)U^n\right)  \\
& + (I-\Pro_h^{n+1})\left( \frac{\ii\ep}{2\alpha^2} \ell_0^n(t)\Dh^n U^n + \frac{1}{k_n}U^n \right), \ t\in I_n. \qed
\end{aligned}
\end{equation}
\end{lemma}
Furthermore, we have the following alternative expression for $\Rs_{2,u}$. 
\begin{lemma}
For $t\in I_n$ we define 
\begin{equation}
\label{Res2new}
\tilde{\Rs}_{2,u}:= -\frac12(t_{n+1}-t)(t-t_n)\,\frac{\ii\ep}{2\alpha^2}\Dh^{n+1}\bar{\partial}W^\nph
{}-\frac{\ii\beta}{\ep\alpha}\, V \sigma - \frac{ \ii\beta}{\ep\alpha} \sigma\epsilon_V.
\end{equation}
Then 
\begin{equation}
\langle \Rs_{2,u} , \psi \rangle = \langle \tilde{\Rs}_{2,u} , \psi \rangle \ \forall \psi \in H_0^1(\varOmega).
\end{equation}
\end{lemma}
\begin{proof}
The result follows immediately from \eqref{diff1}, the definition of $\sigma$ \eqref{Uerror}, and the definition of the elliptic reconstruction \eqref{ERecon}. 
\end{proof}

We are now ready to state the first estimate for the main error $\rho$.
\begin{lemma}[auxiliary estimate for $\rho$] For $t\in I_n$, $0\le n\le N-1$, the following estimate holds:
\begin{equation}
\label{mainerr5}
\begin{aligned}
\ddt \|\rho\| \le \sum_{\substack{j=1\\ j\ne 2}}^4 \|\Rs_{j,u}\| + \|\tilde{\Rs}_{2,u}\| +\frac{|\beta|}{\ep\alpha} \Big( C_{\mathrm{P}}\|\epsilon_U(t) + U(t)\|_{L^\infty(\varOmega)} + C_{\mathrm{S}}\|\sigma(t)\|_{L^3(\varOmega)}\Big) \|\nabla \theta(t)\|.
\end{aligned}
\end{equation}
\end{lemma}
\begin{proof}
In \eqref{mainerr0} we take $\psi = \rho$ and then real parts. For $\Rs_{j,u}$, $j=1,3,4$, and for $\tilde{\Rs}_{2,u}$, which we use in place of $\Rs_{2,u}$ in view of \eqref{Res2new}, we apply the Cauchy--Schwarz inequality, while for $\Rs_{5,u}$ we proceed as follows, using \eqref{dualL2} for the term with $\epsilon_U+U$ and \eqref{dualL3} for the term with $\sigma$:
\begin{equation*}
\Rc \langle \Rs_{5,u}, \rho(t) \rangle \le \frac{|\beta|}{\ep\alpha}\|\nabla \theta(t)\| \|(\epsilon_U + U + \sigma)\overline{\rho(t)}\|_{H^{-1}(\varOmega)}  \le \frac{|\beta|}{\ep\alpha}\|\nabla \theta(t)\| \Big( C_{\mathrm{P}}\|\epsilon_U + U\|_{L^\infty} + C_{\mathrm{S}}\|\sigma\|_{L^3}\Big) \|\rho(t)\|.
\end{equation*}
Estimate \eqref{mainerr5} follows then immediately, after dividing by $\|\rho(t)\|$ as in \eqref{IE3}. 
\end{proof}
The similarity between estimate \eqref{mainerr5} and its time-discrete counterpart \eqref{IE2} is immediately evident.

From \eqref{mainerr5} it is now clear that we need an estimate for $\|\nabla \theta(t)\|$, as we did for the time-discrete scheme, so that we can close the argument and be able to compute the final a posteriori error estimates. Therefore, we next proceed with the main error $\theta$. Recall that $\D \V = |u|^2$ from the elliptic equation of \eqref{SP}.  We also consider the residual $\hat{r}_1$ given by%
\begin{equation}
\label{rfdv} 
\hat{r}_1 := \D v - |\hU|^2.
 \end{equation}
 This is the same as the residual in \eqref{residuals12}, only now $\hat{U}$ is the reconstruction \eqref{TSReconU} instead of \eqref{TR}.
 Then the main error $\theta= \V - v$ satisfies 
 \begin{equation*}
 \D\theta = |u|^2 - |\hU|^2 - \hat{r}_1;%
 \end{equation*}
 compare with the second equation in \eqref{EE}.  Taking the  inner product with $\theta$ we get
 \begin{equation}
 \label{fdpeq1}
 \begin{aligned}
 \|\nabla\theta\|^2 & \le \| |u|^2 - |\hU|^2 \|_{H^{-1}(\varOmega)} \|\nabla\theta\| + \langle \hat{r}_1, \theta \rangle.
 \end{aligned}
 \end{equation}
 Next, we define 
 \begin{equation}
 \label{Ydef}
 Y(t) := \ell_0^n(t)\Dh^n V^n + \ell_1^{n}(t)\Dh^{n+1} V^{n+1}, \ t\in I_n.
 \end{equation}
 From the definition \eqref{SRV} of $v(t)$, and the definition of the elliptic reconstruction \eqref{ERecon} we have 
 \begin{equation*}
 \begin{aligned}
 \langle \D v, \theta \rangle & = \ell_0^n(t) \langle \D \R^n V^n, \theta \rangle + \ell_1^{n}(t) \langle \D \R^{n+1} V^{n+1}, \theta \rangle \notag \\
 &=  \ell_0^n(t) \langle \Dh^n V^n, \theta \rangle + \ell_1^{n}(t) \langle \Dh^{n+1} V^{n+1}, \theta \rangle,
 \end{aligned}
 \end{equation*}
 which in turn gives
 \begin{equation}
  \label{auxP1}
 \langle \D v, \theta \rangle  = \langle Y(t), \theta \rangle,
 \end{equation}
 by \eqref{Ydef}.
Therefore, using the definition \eqref{rfdv} of $\hat{r}_1$ we obtain 
\begin{equation*}
\begin{aligned}
\langle \hat{r}_1, \theta \rangle   =& \langle Y(t) - |U(t)|^2, \theta \rangle +  \langle |U(t)|^2 - |\hU(t)|^2, \theta \rangle, \notag
\end{aligned}
\end{equation*}
and thus
\begin{equation}
\begin{aligned}
\label{auxP2}
\langle \hat{r}_1, \theta \rangle  \le& \left ( \| Y(t) - |U(t)|^2 \|_{H^{-1}} + \| |U(t)|^2 - |\hU(t)|^2 \|_{H^{-1}} \right) \|\nabla\theta\|.
\end{aligned}
\end{equation}
For the first term, we note that $\|\psi\|_{H^{-1}(\varOmega)} \le C_{\mathrm{P}}\|\psi\|$ for $\psi \in H_0^1(\varOmega)$, cf.\ \eqref{dualL2}; hence, $\| Y(t) - |U(t)|^2 \|_{H^{-1}}\le C_{\mathrm{P}}\| Y(t) - |U(t)|^2 \|$.  
Additionally, we have that 
\begin{equation}
\label{auxP3}
| |U|^2 - |\hU|^2 | = | |U| - |\hU| | \ | |U| + |\hU| | \le | U - \hU | \ | |U| + |\hU| | \le \left( |\sigma| + |\epsilon_U| + 2 |U| \right) \left( |\sigma| + |\epsilon_U|  \right).  
\end{equation} 
Hence, for $\varphi\in H^1_0(\varOmega)$, H\"older's inequality, \eqref{PI} and \eqref{SI} give $|\langle |U|^2 - |\hU|^2,\varphi\rangle| \le \big( C_{\mathrm{S}}\|\sigma\|_{L^3} + C_{\mathrm{P}}\|\epsilon_U\|_{L^\infty} + 2C_{\mathrm{P}}\|U\|_{L^\infty}\big)\, \|\,|\sigma| + |\epsilon_U|\,\|\, \|\nabla\varphi\|$, and thus
\begin{equation}
\label{auxP4}
\| |U|^2 - |\hU|^2 \|_{H^{-1}} \le \Big( C_{\mathrm{S}}\|\sigma\|_{L^3} + C_{\mathrm{P}}\|\epsilon_U\|_{L^\infty} + 2C_{\mathrm{P}}\|U\|_{L^\infty} \Big) \big( \|\sigma\| + \|\epsilon_U\| \big).
\end{equation}
Combining \eqref{auxP2} with \eqref{fdpeq1} we conclude the following 
\begin{lemma}[auxiliary estimate for $\theta$]
For $t\in I_n$, the following estimate holds for $\theta$:
\begin{equation}
\label{mainerrp1} 
\|\nabla \theta(t) \| \le  \| |u|^2 - |\hU|^2 \|_{H^{-1}} + \sum_{j=1}^{2} \|\Rs_{j,\V}(t)\|_{H^{-1}}, 
\end{equation}
where $\Rs_{j,\V}$, $1\le j\le 2$, are defined as follows
\begin{align*}
\Rs_{1,\V} := & Y - |U|^2, \\
\Rs_{2,\V} := & |U|^2 - |\hU|^2. \qed
\end{align*}
\end{lemma}
One can clearly observe the similarity between estimate \eqref{mainerrp1} and the corresponding time-discrete estimate \eqref{IE1}.

Using \eqref{mainerrp1} in \eqref{mainerr5}, we immediately obtain the following lemma.
\begin{lemma}[second auxiliary estimate for $\rho$] For $t\in I_n$, the following estimate holds for  $\rho$
\begin{align}
\label{mainerr6}
\ddt \|\rho\| & \le \frac{|\beta|}{\ep\alpha} \left(  C_{\mathrm{P}}\|\epsilon_U(t)\|_{L^\infty(\varOmega)} + C_{\mathrm{S}}\|\sigma(t)\|_{L^3(\varOmega)} + C_{\mathrm{P}}\|U(t)\|_{L^\infty(\varOmega)}\right) \| |u|^2 - |\hU|^2 \|_{H^{-1}} \\
&+  \frac{|\beta|}{\ep\alpha} \left(  C_{\mathrm{P}}\|\epsilon_U(t)\|_{L^\infty(\varOmega)} + C_{\mathrm{S}}\|\sigma(t)\|_{L^3(\varOmega)} + C_{\mathrm{P}}\|U(t)\|_{L^\infty(\varOmega)}\right)\sum_{j=1}^{2} \|\Rs_{j,\V}(t)\|_{H^{-1}} \notag \\
&+ \sum_{\substack{j=1\\ j\ne 2}}^4 \|\Rs_{j,u}\| + \|\tilde{\Rs}_{2,u}\|. \notag
\end{align}
\end{lemma}
 Note that \eqref{mainerr6} is of exactly the same form as \eqref{IE3}.

 We now estimate $\||u|^2-|\hU|^2\|_{H^{-1}}$ as in the proof of Lemma~\ref{densLem}; the difference is that $\hU$ is now the time-space reconstruction \eqref{TSReconU}, which is not computable, and that its part $\sigma$ is measured in $L^3(\varOmega)$. Since $|u|^2-|\hU|^2=|\rho|^2+2\Rc(\bar{\hU}\rho)$ and $\hU=U+\epsilon_U+\sigma$, the estimates \eqref{dualsq}, \eqref{dualL2} and \eqref{dualL3} give
 \begin{equation}\label{densfd}
 \||u|^2-|\hU|^2\|_{H^{-1}} \le C_{\mathrm{S}}\|\rho\|_{L^6}^{\frac12}\|\rho\|^{\frac32} + 2\Big( C_{\mathrm{P}}\|\epsilon_U\|_{L^\infty} + C_{\mathrm{S}}\|\sigma\|_{L^3} + C_{\mathrm{P}}\|U\|_{L^\infty}\Big)\|\rho\|.
 \end{equation}
 Moreover, $\|\rho\|_{L^6}\le\|u\|_{L^6}+\|\hU\|_{L^6}\le C_{\mathrm{GN}}\,\|u_0\|^{1-\frac d3}G(u_0)^{\frac d3}+\|\hU\|_{L^6}$ by Lemma~\ref{aprioriLem}, and $\|\rho\|\le\|u_0\|+\|\hU\|$ by the mass conservation \eqref{MC}. Hence, $\||u|^2-|\hU|^2\|_{H^{-1}}\le\Hf(\hU,u_0;t)\,\|\rho\|$, where, for the fully discrete scheme, $\Hf$ is defined as
 \begin{equation}
 \label{defHfd}
 \begin{aligned}
 \Hf(\hU, u_0; t) := {}& C\left( \|u_0\|^{1-\frac d3}G(u_0)^{\frac d3} + \|\hU(t)\|_{L^6} \right)^{\frac12}   \left( \|u_0\| + \|\hU(t)\|\right)^{\frac12} \\
 & + 2 \Big( C_{\mathrm{P}}\|\epsilon_U(t)\|_{L^\infty} + C_{\mathrm{S}}\|\sigma(t)\|_{L^3} + C_{\mathrm{P}}\|U(t)\|_{L^\infty}\Big).
 \end{aligned}
 \end{equation}
 Using this in \eqref{mainerr6}, applying Gronwall's inequality and re-defining $\eta(t)$ from \eqref{etaU} as follows:
 \begin{equation}
 \label{etaUrec}
 \begin{aligned}
 \eta(t)  :=  & \exp\left( \frac{|\beta|}{\ep\alpha} \int_{t_n}^t \Hf(\hU, u_0; \tau) \left(  C_{\mathrm{P}}\|\epsilon_U(\tau)\|_{L^\infty(\varOmega)} + C_{\mathrm{S}}\|\sigma(\tau)\|_{L^3(\varOmega)} + C_{\mathrm{P}}\|U(\tau)\|_{L^\infty(\varOmega)}\right) \,d\tau \right) \\
 & \times \left(\|\rho(t_n)\| +\frac{|\beta|}{\ep\alpha}  \sum_{j=1}^{2}  \int_{t_n}^t \|\Rs_{j,\V}(\tau)\|_{H^{-1}} \left( C_{\mathrm{P}}\|\epsilon_U(\tau)\|_{L^\infty(\varOmega)} + C_{\mathrm{S}}\|\sigma(\tau)\|_{L^3(\varOmega)} + C_{\mathrm{P}}\|U(\tau)\|_{L^\infty(\varOmega)}\right) \,d\tau \right. \\
 & \left. + \sum_{\substack{j=1\\ j\ne 2}}^{4} \int_{t_n}^t \|\Rs_{j,u}(\tau)\|\,d\tau + \int_{t_n}^t \|\tilde{\Rs}_{2,u}(\tau)\|\,d\tau \right), 
 \end{aligned}
 \end{equation}
we immediately obtain the following 
\begin{theorem}[preliminary estimates for the main error] \label{ThPrelErr}
For $t\in I_n, \ 0\le n \le N-1$ the following estimates are valid 
\begin{align}
& \|\rho(t)\| \le \eta(t),     \label{estimRho} \\
& \|\nabla\theta(t)\| \le \Hf(\hU, u_0; t) \eta(t) + \sum_{j=1}^{2} \|\Rs_{j,\V}(t)\|_{H^{-1}}. \label{estimGTheta}
\end{align}
\end{theorem} 
We are now almost ready to state the a posteriori error estimates for the main errors. Before that we need to work on the term $\Hf(\hU, u_0; t)$, which is no longer an a posteriori quantity, since $\hU$ in \eqref{TSReconU} is not a computable quantity. However, $\Hf(\hU,u_0;t)$ depends on $\hU$ only through the norms $\|\hU(t)\|$, $\|\hU(t)\|_{L^6}$, $\|\epsilon_U(t)\|_{L^\infty}$ and $\|\sigma(t)\|_{L^3}$, and it is nondecreasing with respect to each one of them. Since $\hU=U+\epsilon_U+\sigma$, the estimates \eqref{ltime0}, \eqref{ltimeL6}, \eqref{lellu} and \eqref{lelluinf} give, for $t\in I_n$,
\begin{equation}
\label{Uhatbounds}
\begin{aligned}
\|\hU(t)\| & \le \|U(t)\| + \Eloc^{T,0}_{n+1} + C_2\, \Eloc^{S,U}_{n+1}, \\
\|\hU(t)\|_{L^6} & \le \|U(t)\|_{L^6} + \Eloc^{T,\infty}_{n+1} + C\,C_\infty \Eloc^{S,U}_{n+1,\infty}.
\end{aligned}
\end{equation}
The norms $\|\epsilon_U(t)\|_{L^\infty}$ and $\|\sigma(t)\|_{L^3}$ are estimated in \eqref{lelluinf} and \eqref{ltimeL3}, respectively.
 
 We close this subsection with the theorem on the a posteriori estimates for the main errors.
 \begin{theorem}[a posteriori estimates of the main errors $\rho$ and $\theta$]
 \label{MainErrsRQ}
 Let $1\le d\le 3$. For $t\in I_n$, we define 
 \begin{align*}
 \M_1(U, u_0; t) & :=  C\left(\|u_0\|^{1-\frac d3}G(u_0)^{\frac d3} + \Eloc_{n+1}^{T,\infty}  + C\,C_{\infty}\Eloc^{S,U}_{n+1, \infty} + \|U(t)\|_{L^6} \right)^{\frac12} \\ 
& \quad\times   \left( \|u_0\| + \Eloc^{T,0}_{n+1} + C_2 \Eloc^{S,U}_{n+1} + \|U(t)\| \right)^{\frac12} 
+ 2\left(C_{\mathrm{S}}\,\big(\Eloc^{T,0}_{n+1}\,\Eloc^{T,\infty}_{n+1}\big)^{\frac12}  + C_{\mathrm{P}}C_{\infty}\Eloc^{S,U}_{n+1, \infty} + C_{\mathrm{P}}\|U(t)\|_{L^\infty} \right),  \\
\M(U, u_0; t) & := \frac{|\beta|}{\ep\alpha}  \M_1(U, u_0; t) \times \left( C_{\mathrm{S}}\,\big(\Eloc^{T,0}_{n+1}\,\Eloc^{T,\infty}_{n+1}\big)^{\frac12}  + C_{\mathrm{P}}C_{\infty}\Eloc^{S,U}_{n+1, \infty} + C_{\mathrm{P}}\|U(t)\|_{L^\infty} \right), \\
\Les^{n+1}_U & := \frac{|\beta|}{\ep\alpha}  \left(   C_{\mathrm{S}}\,\big(\Eloc^{T,0}_{n+1}\,\Eloc^{T,\infty}_{n+1}\big)^{\frac12}  + C_{\mathrm{P}}C_{\infty}\Eloc^{S,U}_{n+1, \infty} +   C_{\mathrm{P}}\big(\|U^n\|_{L^\infty}  + \|U^{n+1}\|_{L^\infty}\big)\right), \\
\Eloc^{S,1}_{n+1} & := \Les^{n+1}_U \times \tilde{\Eloc}^{S,1}_{n+1}, \quad \tilde{\Eloc}^{S,1}_{n+1} := k_n C_2 \Big( \frac{\ep\alpha}{|\beta|}\Les^{n+1}_U  +  C_{\mathrm{P}}\big(\|U^n\|_{L^\infty}  + \|U^{n+1}\|_{L^\infty}\big) \Big)  \Eloc^{S,U}_{n+1}, \\
\Eloc^{S,2}_{n+1} & := \frac{k_n^2}{4} C_2 \eta_{2,\Xb^{n+1}}(\pa W^{\nph}), \\
\Eloc^{S,3}_{n+1} & := k_n \hat{C}_2 \eta_{2,\widehat{\Xb}^{n+1}}\left(\frac{U^{n+1}}{k_n}, \frac{U^n}{k_n}\right), \\
\Eloc^{S,4}_{n+1} & := k_n \frac{|\beta|}{\ep\alpha} C_2 \left( C_{\infty}\Eloc^{S,U}_{n+1, \infty} +   \|U^n\|_{L^\infty}  + \|U^{n+1}\|_{L^\infty}  \right)  \Eloc^{S,V}_{n+1}, \\
\Eloc^{T,1}_{n+1} & := \Les^{n+1}_U \times \tilde{\Eloc}^{T,1}_{n+1}, \quad  \tilde{\Eloc}^{T,1}_{n+1} := k_n \Big( \frac{\ep\alpha}{|\beta|}\Les^{n+1}_U  +  C_{\mathrm{P}}\big(\|U^n\|_{L^\infty}  + \|U^{n+1}\|_{L^\infty}\big) \Big)  \Eloc^{T,0}_{n+1}, \\
\Eloc^{T,2}_{n+1} & := \frac{k_n^3}{12}\, \frac{\ep}{2\alpha^2} \left \| \Dh^{n+1} \pa W^{\nph} \right \| \\
& + \left(  \frac{|\beta|}{\ep\alpha} \int_{I_n} \| V(t)\|_{L^{\infty}}\,  dt  + k_n \frac{|\beta|}{\ep\alpha}C_{\infty}\Eloc^{S,V}_{n+1, \infty}  \right) \Eloc^{T,0}_{n+1}, \\
\Eloc^{SP,1}_{n+1} & := \Les^{n+1}_U \times \tilde{\Eloc}^{SP,1}_{n+1}, \quad \tilde{\Eloc}^{SP,1}_{n+1} := C_{\mathrm{P}}\int_{I_n} \| (Y - |U|^2)(t)\| dt, \\
\Eloc^{SP,2}_{n+1} & :=  \frac{|\beta|}{\ep\alpha} \int_{I_n} \| (V U - \Pro_h^{n+1} \I_{\nph}(\Vsc U))(t)\| dt \\
& \hspace{-0.5cm} + C_2 \frac{|\beta|}{\ep\alpha} \int_{I_n} \| V(t)\|_{L^{\infty}} \Big( \ell_0^n(t)\,\eta_{2,\Xb^n}(U^n) +  \ell_1^n(t)\, \eta_{2,\Xb^{n+1}}(U^{n+1}) \Big)\, dt, \\
\Eloc^{C}_{n+1} & :=  \int_{I_n} \| ( I - \Pro_h^{n+1}) \left( \frac{U^n}{k_n} + \frac{\ii\ep}{2\alpha^2} \ell_0^n(t)\Dh^n U^n \right)\| dt, \\
\Eloc^{SP,\infty}_{n+1} & {}:= \frac{1}{k_n}\Big( \tilde{\Eloc}^{S,1}_{n+1} + \tilde{\Eloc}^{T,1}_{n+1} \Big) + C_{\mathrm{P}}\sup_{t\in I_n} \| (Y - |U|^2)(t)\|.
\end{align*}
 Then, for $0\le n \le N-1$, the following local estimates are valid for the main errors $\rho = u - \hat{U}$ and $\theta = \V - v$
 \begin{equation}
 \label{umainapost}
 \sup_{t\in I_n} \|\rho(t)\| \le \exp\left( \int_{I_n}  \M(U, u_0; t) dt \right)\times \left( \|\rho(t_n)\| + \sum_{j=1}^{4}  \Eloc^{S,j}_{n+1}  + \Eloc^{T,1}_{n+1} + \Eloc^{T,2}_{n+1}  + \Eloc^{SP,1}_{n+1} + \Eloc^{SP,2}_{n+1} + \Eloc^{C}_{n+1}\right),  
 \end{equation}
 \begin{align}
 \label{vmainapost}
  \sup_{t\in I_n} \|\nabla\theta(t)\| & \le  \sup_{t\in I_n}  \M_1(U, u_0; t)  \exp\left( \int_{I_n}  \M(U, u_0; t) dt \right) \\
 \notag & \hspace{-1.5cm} \times \left(  \|\rho(t_n)\|  + \sum_{j=1}^{4}  \Eloc^{S,j}_{n+1}  +  \sum_{j=1}^2 \Eloc^{T,j}_{n+1} +   \sum_{j=1}^2 \Eloc^{SP,j}_{n+1} + \Eloc^{C}_{n+1} \right) + \Eloc^{SP,\infty}_{n+1}.
 \end{align}
 In addition, the following global estimates hold true for $1\le m \le N$ 
 \begin{align}
 \label{globaluapost}
 \sup_{0\le t \le t_m } \|\rho(t)\| & \le \exp\left( \sum_{n=0}^{m-1} \int_{I_n}  \M(U, u_0; t) dt \right) \\ 
 \notag & \hspace{-0.5cm}  \times \left( \|u_0 - U^0\| + C_2 \eta_{2,\Xb^0}(U^0) + \sum_{j=1}^{4}  \E^{S,j}_{m}  + \E^{T,1}_{m} + \E^{T,2}_{m}  + \E^{SP,1}_{m} + \E^{SP,2}_{m} + \E^{C}_{m}\right),  
 \end{align}
 \begin{align}
 \label{globalvapost}
 \sup_{0\le t \le t_m } \|\nabla\theta(t)\| & \le  \sup_{0\le t \le t_m }  \M_1(U, u_0; t)  \exp\left( \sum_{n=0}^{m-1}  \int_{I_n}  \M(U, u_0; t) dt \right) \\
 \notag & \hspace{-1.75cm}  \times \left( \|u_0 - U^0\| + C_2 \eta_{2,\Xb^0}(U^0) + \sum_{j=1}^{4}  \E^{S,j}_{m}  +  \sum_{j=1}^2\E^{T,j}_{m} +  \sum_{j=1}^2 \E^{SP,j}_{m} + \E^{C}_{m} \right) + \E^{SP,\infty}_{m}, 
 \end{align}
 where 
 \begin{align}
  & \E^{S,j}_{m}  := \sum_{n=1}^m  \Eloc^{S,j}_{n} , \ 1\le j \le 4 , \qquad   \E^{T,j}_{m}  := \sum_{n=1}^m  \Eloc^{T,j}_{n} , \ 1\le j \le 2, \label{gSTm} \\
  & \E^{SP,\infty}_{m}  := \max_{1\le n\le m}  \Eloc^{SP,\infty}_{n}, \notag \\
  & \E^{SP,j}_{m}  := \sum_{n=1}^m  \Eloc^{SP,j}_{n} , \ 1\le j \le 2 , \qquad   \E^{C}_{m}  := \sum_{n=1}^m  \Eloc^{C}_{n}. \label{gSPCm} 
 \end{align}
 \end{theorem}
 \begin{proof}
 In what follows we will repeatedly use \eqref{lellu}, \eqref{lelluinf}, \eqref{ltime0}, \eqref{ltimeL6} and \eqref{ltimeL3}  where appropriate. Using \eqref{Uhatbounds} and the monotonicity of $\Hf$ with respect to the norms of $\hU$, $\epsilon_U$ and $\sigma$, we see that 
 \begin{equation*}
 \Hf(\hU, u_0; t) \le  \M_1(U, u_0; t) . 
 \end{equation*}
 Using the above estimate we readily obtain that the integrand in the exponent of \eqref{etaUrec} is bounded by $\M(U, u_0; t)$.  Next we estimate each of the remaining terms in the upper bound of \eqref{etaUrec}. 
 It is straightforward to see that 
 \begin{align*}
 & \int_{I_n}\|\Rs_{1,\V}(t)\|_{H^{-1}}dt \le \tilde{\Eloc}^{SP,1}_{n+1}, \quad \int_{I_n}\|\Rs_{2,\V}(t)\|_{H^{-1}}dt \le \tilde{\Eloc}^{S,1}_{n+1} + \tilde{\Eloc}^{T,1}_{n+1}, \\
 & \int_{I_n}\|\Rs_{1,u}(t)\|dt \le {\Eloc}^{S,3}_{n+1} +  {\Eloc}^{S,2}_{n+1} +  {\Eloc}^{C}_{n+1}, \quad  \int_{I_n}\|\tilde{\Rs}_{2,u}(t)\|dt \le {\Eloc}^{T,2}_{n+1}, \\
 & \int_{I_n}\|\Rs_{3,u}(t)\|dt \le {\Eloc}^{SP, 2}_{n+1} , \quad   \int_{I_n}\|\Rs_{4,u}(t)\|dt\le {\Eloc}^{S, 4}_{n+1}.
 \end{align*}
 Here, the estimate of $\Rs_{1,\V}$ follows from \eqref{dualL2}, the one of $\Rs_{2,\V}$ from \eqref{auxP4}, and the one of $\tilde{\Rs}_{2,u}$ from \eqref{Res2new}.
 Moreover, for $t\in I_n$ we have $\frac{|\beta|}{\ep\alpha}\big(C_{\mathrm{P}}\|\epsilon_U(t)\|_{L^\infty} + C_{\mathrm{S}}\|\sigma(t)\|_{L^3} + C_{\mathrm{P}}\|U(t)\|_{L^\infty}\big)\le\Les^{n+1}_U$ and $\sum_{j=1}^{2}\|\Rs_{j,\V}(t)\|_{H^{-1}}\le\Eloc^{SP,\infty}_{n+1}$.
 The result is obtained by using the above relations in \eqref{etaUrec} and Theorem \ref{ThPrelErr}. 
 \end{proof}
 
 The local estimate \eqref{umainapost} contains the error $\|\rho(t_n)\|$ at the beginning of $I_n$, which is not a computable quantity for $n\ge1$. It is bounded through the estimate on the previous interval, as follows. We set $\Eloc^{LOC}_0:=\|u_0-U^0\| +C_2\eta_{2,\Xb^0}(U^0)$ and, for $0\le n\le N-1$,
 \begin{equation}
 \label{ELOCdef}
 \Eloc^{LOC}_{n+1} := \exp\left( \int_{I_n}  \M(U, u_0; t)\, dt \right)\times \left( \Eloc^{LOC}_{n} + \sum_{j=1}^{4}  \Eloc^{S,j}_{n+1}  + \Eloc^{T,1}_{n+1} + \Eloc^{T,2}_{n+1}  + \Eloc^{SP,1}_{n+1} + \Eloc^{SP,2}_{n+1} + \Eloc^{C}_{n+1}\right).
 \end{equation}
 Since $\rho(0)=u_0-\R^0U^0$, the estimate \eqref{resdER1} gives $\|\rho(0)\|\le\Eloc^{LOC}_0$. Therefore, since $\rho$ is continuous in $[0,T]$, the estimate \eqref{umainapost} and induction on $n$ yield
 \begin{equation}
 \label{rhoLOC}
 \sup_{t\in I_n} \|\rho(t)\| \le \Eloc^{LOC}_{n+1}, \qquad 0\le n\le N-1.
 \end{equation}
 
 \subsection{Improved A Posteriori Estimates}
 As in the time-discretization, improved a posteriori estimates  for $\rho$ and $\theta$ are valid for all $1\le d\le 3$. To this end, in the estimate \eqref{densfd}  we now use \eqref{rhoLOC}, instead of the mass conservation \eqref{MC}, to bound $\|\rho(t)\|^{\frac12}$. We state the result below. 
 
 \begin{theorem}[improved a posteriori error estimates for the main errors]
 \label{fdImprApost}
 Let $1\le d\le 3$ and let $\Eloc^{LOC}_{n+1}$, $0\le n\le N-1$, be given by \eqref{ELOCdef}. With the notation of Theorem \ref{MainErrsRQ}, for $t\in I_n$ we define
 \begin{align*}
 \Kc_1(U, u_0; t) & {}:=  C\left(\|u_0\|^{1-\frac d3}G(u_0)^{\frac d3} + \Eloc_{n+1}^{T,\infty}  + C\,C_{\infty}\Eloc^{S,U}_{n+1, \infty} + \|U(t)\|_{L^6} \right)^{\frac12} \left( \Eloc^{LOC}_{n+1} \right)^{\frac12} \\
 & \quad + 2\left(C_{\mathrm{S}}\,\big(\Eloc^{T,0}_{n+1}\,\Eloc^{T,\infty}_{n+1}\big)^{\frac12}  + C_{\mathrm{P}}C_{\infty}\Eloc^{S,U}_{n+1, \infty} + C_{\mathrm{P}}\|U(t)\|_{L^\infty} \right), \\
 \Kc(U, u_0; t) & {}:= \frac{|\beta|}{\ep\alpha}\,  \Kc_1(U, u_0; t) \times \left( C_{\mathrm{S}}\,\big(\Eloc^{T,0}_{n+1}\,\Eloc^{T,\infty}_{n+1}\big)^{\frac12}  + C_{\mathrm{P}}C_{\infty}\Eloc^{S,U}_{n+1, \infty} + C_{\mathrm{P}}\|U(t)\|_{L^\infty} \right);
 \end{align*}
 i.e., $\Kc_1(U, u_0; t)$ is defined like $\M_1(U, u_0; t)$, with the only difference that the term $\|u_0\| + \Eloc^{T,0}_{n+1} + C_2 \Eloc^{S,U}_{n+1} + \|U(t)\|$ is replaced by $\Eloc^{LOC}_{n+1}$, and $\Kc(U, u_0; t)$ is defined like $\M(U, u_0; t)$, with $\M_1(U, u_0; t)$ replaced by $\Kc_1(U, u_0; t)$. Then the estimates \eqref{umainapost}, \eqref{vmainapost}, \eqref{globaluapost} and \eqref{globalvapost} of Theorem \ref{MainErrsRQ} are valid with $\M_1(U, u_0; t)$ and $\M(U, u_0; t)$ replaced by $\Kc_1(U, u_0; t)$ and $\Kc(U, u_0; t)$, respectively.
 \end{theorem}
 
 \subsection{A Posteriori Error Estimates for the Fully Discrete Scheme}
 We conclude this section by presenting the theorems with the a posteriori error estimates for $e_u=u-U$ in the $L^{\infty}(L^2)$-norm and for $e_{\V}=\V - V$ in the $L^{\infty}(H^1)$-norm. 
 
\begin{theorem}[a posteriori estimates for $u-U$ and $\V-V$]\label{thrm:main} 
With the notation of Theorem \ref{MainErrsRQ}, let $\Eloc^{LOC}_{n+1}$, $0\le n\le N-1$, be given by \eqref{ELOCdef}, and let $\E^{GLOB}_m$, $1\le m\le N$, be the right-hand side of \eqref{globaluapost}. Then the following local estimates are valid for $0\le n\le N-1$:
\begin{align}
\sup_{t\in I_n} \|(u-U)(t)\|  & \le C_2 \Eloc^{S,U}_{n+1} + \Eloc^{T,0}_{n+1} + \Eloc^{LOC}_{n+1}, \label{locapostu} \\
\sup_{t\in I_n} \|\nabla(\V-V)(t)\|  & \le C_{H^1} \Eloc^{S,V}_{n+1,H^1} + \sup_{t\in I_n} \M_1(U, u_0; t)\  \Eloc^{LOC}_{n+1} + 
\Eloc^{SP,\infty}_{n+1}. \label{locapostv}
\end{align}
Moreover, the following global estimates are valid for $1\le m\le N$: 
\begin{align}
\sup_{0\le t\le t_m} \|(u-U)(t)\|  & \le C_2 \E^{S,U}_{m} + \E^{T,0}_{m} + \E^{GLOB}_{m}, \label{globapostu} \\
\sup_{0\le t \le t_m} \|\nabla(\V-V)(t)\|  & \le C_{H^1} \E^{S,V}_{m,H^1} + \sup_{0\le t\le t_m} \M_1(U, u_0; t)\  \E^{GLOB}_{m} + 
\E^{SP,\infty}_{m}. \label{globapostv}
\end{align}
\end{theorem}
\begin{proof}
We write 
\begin{equation*}
\|u - U\| \le   \|\rho\| + \|\sigma\| + \|\epsilon_U\| \quad\text{ and }\quad  \|\nabla(\V - V)\| \le \|\nabla \theta\| + 
\|\nabla \epsilon_V\|.
\end{equation*}
Then \eqref{locapostu} is obtained using \eqref{lellu}, \eqref{ltime0} and \eqref{rhoLOC}, while \eqref{locapostv} is derived using \eqref{loch1v}, \eqref{vmainapost} and $\|\rho(t_n)\|\le\Eloc^{LOC}_n$. The global estimates follow similarly from \eqref{globaluapost}, \eqref{globalvapost}, \eqref{gtime0}, \eqref{gellu} and \eqref{globh1v}.
\end{proof}

The estimates of the last theorem rely on Theorem \ref{MainErrsRQ}. Using Theorem \ref{fdImprApost} in its place, we obtain the improved a posteriori error estimates for the fully discrete scheme.

\begin{theorem}[improved a posteriori estimates for $u-U$ and $\V-V$]
\label{fdFinalImpr}
Let $1\le d\le 3$. With the notation of Theorems \ref{MainErrsRQ} and \ref{fdImprApost}, we set $\Eloc^{LOC,\Kc}_{0}:=\Eloc^{LOC}_0=\|u_0-U^0\| +C_2\eta_{2,\Xb^0}(U^0)$ and we define, for $0\le n\le N-1$ and $1\le m\le N$,
\begin{align*}
\Eloc^{LOC,\Kc}_{n+1} & {}:= \exp\left( \int_{I_n}  \Kc(U, u_0; t)\, dt \right)\times \left( \Eloc^{LOC,\Kc}_{n} + \sum_{j=1}^{4}  \Eloc^{S,j}_{n+1}  + \sum_{j=1}^2\Eloc^{T,j}_{n+1} + \sum_{j=1}^2\Eloc^{SP,j}_{n+1} + \Eloc^{C}_{n+1}\right), \\
\E^{GLOB,\Kc}_{m} & {}:= \exp\left( \sum_{n=0}^{m-1} \int_{I_n}  \Kc(U, u_0; t)\, dt \right)\times \left( \Eloc^{LOC}_0 + \sum_{j=1}^{4}  \E^{S,j}_{m}  + \sum_{j=1}^2\E^{T,j}_{m} + \sum_{j=1}^2\E^{SP,j}_{m} + \E^{C}_{m}\right),
\end{align*}
with the global estimators of \eqref{gSTm} and \eqref{gSPCm}. Then the following local estimates are valid for $0\le n\le N-1$:
\begin{align}
\sup_{t\in I_n} \|(u-U)(t)\|  & {}\le C_2 \Eloc^{S,U}_{n+1} + \Eloc^{T,0}_{n+1} + \Eloc^{LOC,\Kc}_{n+1}, \label{locapostuK} \\
\sup_{t\in I_n} \|\nabla(\V-V)(t)\|  & {}\le C_{H^1} \Eloc^{S,V}_{n+1,H^1} + \sup_{t\in I_n} \Kc_1(U, u_0; t)\  \Eloc^{LOC,\Kc}_{n+1} + \Eloc^{SP,\infty}_{n+1}. \label{locapostvK}
\end{align}
Moreover, the following global estimates are valid for $1\le m\le N$:
\begin{align}
\sup_{0\le t\le t_m} \|(u-U)(t)\|  & {}\le C_2 \E^{S,U}_{m} + \E^{T,0}_{m} + \E^{GLOB,\Kc}_{m}, \label{globapostuK} \\
\sup_{0\le t \le t_m} \|\nabla(\V-V)(t)\|  & {}\le C_{H^1} \E^{S,V}_{m,H^1} + \sup_{0\le t\le t_m} \Kc_1(U, u_0; t)\  \E^{GLOB,\Kc}_{m} + \E^{SP,\infty}_{m}. \label{globapostvK}
\end{align}
\end{theorem}

\section{Numerical Experiments}\label{SecNumerics}

In this section we discuss a numerical experiment for $d=1$ and we verify numerically, for uniform partitions in time and space, that the time, spatial and mixed a posteriori error estimators indeed converge with optimal order. To that end we consider the following manufactured solution $(u,\V)$ for \eqref{SP} with appropriate right-hand sides:
\begin{equation}
\label{exactsol}
\V(x,t) = e^t (1-x^2)^4 \sin(\pi(1-x^2)), \quad u(x,t) = (1+\ii) \V(x,t), \quad x\in(-1,1), \ t\in[0,1],
\end{equation}
with $\ep=\alpha=\beta=1$. The relaxation CNFE scheme \eqref{SPFD} and the corresponding a posteriori estimators were implemented in a double-precision C-code using B-splines of degree $r$, $r\in\mathbb{N}$, as a basis for the finite element spaces $\Xb^n$, $0\le n\le N.$ We set equal to one all the absolute constants appearing in the final a posteriori error estimators.

\begin{remark}
The design of a time-space adaptive algorithm based on the a posteriori error estimates of the paper and its numerical validation in terms of accuracy, effectiveness, and robustness for the approximation of the solution $(u,\V)$ of \eqref{SP} will be the subject of a forthcoming paper. This forthcoming work will also include the discussion of the numerical behavior of the exponential terms of Theorems~\ref{thrm:main} and~\ref{fdFinalImpr}, numerical experiments in two and three spatial dimensions, and the case of time-dependent coefficients.
\end{remark}

In the next subsections we consider a series of different runs for the SPS \eqref{SP} with exact solution \eqref{exactsol}. Let $\ell\in\mathbb{N}$ count the different realizations (runs), $k(\ell)$ be the corresponding  time-step and $h(\ell)$ be the corresponding mesh size. When there is no danger of confusion, we drop the dependence on $\ell$ and we write just $k$ and $h.$

\subsection{Time Estimators}
To evaluate the optimality of the time estimators $\E_{N}^{T,0}, \E_{N}^{T,1}$ and $\E_{N}^{T,2}$ we study their experimental order of convergence (EOC).  Recall from \eqref{gtime0} and \eqref{gSTm} that
$$
 \E_{N}^{T,0} = \max_{1\le n\le N}  \Eloc_{n}^{T,0}, \quad   \E_{N}^{T,j} = \sum_{n=1}^{N}  \Eloc_{n}^{T,j}, \ j=1,2 .
$$
We choose quintic splines, $r=5$ in \eqref{femspace},  for the space discretization with $h=0.002$, thus the resulting spatial discretization error is negligible. 

The EOC for each time estimator $\E_{N}^{T,j} $, $j=0,1,2$, is computed as follows:
\begin{equation*}
\text{EOC}_{T,j}:=\frac{\log(\E_{N}^{T,j}(\ell)/\E_{N}^{T,j}(\ell+1))} {\log(k({\ell})/k({\ell+1}))},
\end{equation*}
where $\E_{N}^{T,j}(\ell)$ and $\E_{N}^{T,j}(\ell+1)$ denote the values of the estimators in two consecutive implementations with time-steps $k(\ell)$ and $k(\ell+1)$, respectively.

In Table~\ref{Testim} the values of the time estimators $\E_{N}^{T,j} $ along with the corresponding $\text{EOC}_{T,j}$, $0\le j\le 2$, are presented.  Recall that the method is formally second-order accurate with respect to time. The optimal convergence rate of $2$ is observed for all time estimators. 
\begin{table}[htp]
\caption{ EOC of time estimators $ \E_{N}^{T,j}, \ 0\le j\le 2$ }
\begin{center}
\begin{tabular}{||c||c|c|c|c|c|c||} \hline
$k$		&$\E_{N}^{T,0}$ & 	EOC         & $\E_{N}^{T,1}$ & 	EOC 	&  $\E_{N}^{T,2}$ &	EOC		\\ \hline
1.00e-02	&	1.49e-04	&			&	3.31e-04	&			&	2.31e-03	&				\\ \hline
5.00e-03	&	3.72e-05	&	2.004	&	8.16e-05	&	2.019	&	5.79e-04	&	1.995		\\ \hline
2.50e-03	&	9.28e-06	&	2.002	&	2.03e-05	&	2.009	&	1.45e-04	&	1.997		\\ \hline
1.25e-03	&	2.32e-06	&	2.001	&	5.05e-06	&	2.005	&	3.63e-05	&	1.996		\\ \hline
6.25e-04	&	5.80e-07	&	2.000	&	1.26e-06	&	2.002	&	9.10e-06	&	1.998		\\ \hline
 \end{tabular}
\end{center}
\label{Testim}
\end{table}

\subsection{Space \& Mixed Estimators }
We next investigate numerically the behavior of the space estimators $\E^{S,j}_N, \ {1\le j\le 4}$ \eqref{gSTm}, and of the mixed estimators $\E^{SP,j}_N, j=1,2$ \eqref{gSPCm}  by computing their EOC. We choose uniform meshes of size $h$ and linear finite elements. 
Here, we take $k=h$, due to the presence of \emph{mixed} terms involving both discretization parameters $h$ and $k$, e.g., in $ \E_{N}^{SP,1}$; with this choice the error of the scheme is of second order in $h$. The time integrals appearing in $ \E_{N}^{SP,1}, \  \E_{N}^{SP,2}$ are approximated numerically by the midpoint rule, thus the quadrature error is of the same order as the scheme. The coarsening estimator $\E_{N}^{C}$ vanishes identically in the case of uniform space discretizations, and thus it is not presented here. 

Similarly to the time estimators, the EOC for each space and mixed estimator is computed as follows:
\begin{equation*}
\begin{aligned}
&\text{EOC}_{S,j}:=\frac{\log(\E_{N}^{S,j}(\ell)/\E_{N}^{S,j}(\ell+1))} {\log(h({\ell})/h({\ell+1}))},\, 1\le j\le 4 \ \text{ and }\\
 & \text{EOC}_{SP,j}:=\frac{\log(\E_{N}^{SP,j}(\ell)/\E_{N}^{SP,j}(\ell+1))} {\log(h({\ell})/h({\ell+1}))},\, 1\le j\le 2, 
\end{aligned}
\end{equation*}
respectively, where $h(\ell)$ and $h(\ell+1)$ are the mesh sizes of consecutive realizations.

The EOC of the space estimators $\E^{S,j}_N, \ 1\le j\le 4$ for linear finite elements is presented in  Table \ref{Sestim}. Estimators $ \E^{S,{1}}_N, \E^{S,{3}}_N, \E^{S,4}_N $ have the optimal EOC of $2$. The estimator $\E^{S,{2}}_N$  exhibits super-convergent  behavior with EOC of $3$. This is reasonable, as from its definition, cf. Theorem~\ref{MainErrsRQ}, it is expected to be first order in time and optimal order (hence second order in this case) in space. The EOC of the mixed estimators $\E^{SP,j}_N$, $j=1,2$, is presented in Table~\ref{Sestim1}; both have the optimal EOC of $2$.
\begin{table}[htp]\setlength{\tabcolsep}{4pt}%
\caption{EOC of space estimators  $ \E_{N}^{S,j}, \ 1\le j\le 4$ : linear elements }
\begin{center}
\begin{tabular}{||c||c|c|c|c|c|c|c|c|c|c||} \hline
$h$          	& $\E_{N}^{S,1}$ &  EOC         &$\E_{N}^{S,2}$ & EOC            &$\E_{N}^{S,3}$ & EOC            & $\E_{N}^{S,4}$ &  EOC                 \\ \hline
5.00e-03	&	1.28e-03	&			&	1.84e-05	&			&	3.55e-04	&			&	8.78e-06	&			\\ \hline
2.50e-03	&	3.13e-04	&	2.026	&	2.22e-06	&	3.048	&	8.89e-05	&	1.997	&	2.18e-06	&	2.013		\\ \hline
2.00e-03	&	2.00e-04	&	2.013	&	1.13e-06	&	3.032	&	5.69e-05	&	1.998	&	1.39e-06	&	2.008		\\ \hline
1.33e-03	&	8.86e-05	&	2.009	&	3.32e-07	&	3.024	&	2.53e-05	&	1.999	&	6.17e-07	&	2.006		\\ \hline
1.00e-03	&	4.97e-05	&	2.006	&	1.40e-07	&	3.001	&	1.42e-05	&	1.999	&	3.46e-07	&	2.004		\\ \hline
\end{tabular}
\end{center}
\label{Sestim}
\end{table}

\begin{table}[htp]
\caption{EOC of mixed estimators  $ \E_{N}^{SP,j}, \ j=1,2$ : linear elements }
\begin{center}
\begin{tabular}{||c||c|c|c|c||} \hline
$h$           & $\E_{N}^{SP,1}$ &  EOC       & $\E_{N}^{SP,2}$ &  EOC    	     \\ \hline
5.00e-03	&	1.54e-05	&			&	1.62e-04	&				\\ \hline
2.50e-03	&	3.80e-06	&	2.016	&	4.05e-05	&	2.004		\\ \hline
2.00e-03	&	2.43e-06	&	2.008	&	2.59e-05	&	2.002		\\ \hline
1.33e-03	&	1.08e-06	&	2.005	&	1.15e-05	&	2.002		\\ \hline
1.00e-03	&	6.05e-07	&	2.003	&	6.47e-06	&	2.001		\\ \hline
\end{tabular}
\end{center}
\label{Sestim1}
\end{table}

\section*{Acknowledgments}
The authors would like to thank  Dr Stephen Metcalfe for fruitful discussions at the beginning of this project.

\end{document}